\documentclass[11pt,a4paper]{article}
\usepackage[margin=29mm]{geometry}
\usepackage{tikz}
\usepackage{tikz-cd}
\usepackage{amsmath,amssymb,amsthm,booktabs,mathtools,mathrsfs}
\usepackage{Symbols}
\usepackage{PrymSymbols}
\usepackage[hidelinks]{hyperref}
\theoremstyle{plain}
\newtheorem{theorem}{Theorem}[section]
\newtheorem{lemma}[theorem]{Lemma}
\newtheorem{proposition}[theorem]{Proposition}
\newtheorem{corollary}[theorem]{Corollary}
\newtheorem{mainthm}{Theorem}

\theoremstyle{definition}
\newtheorem{definition}[theorem]{Definition}
\theoremstyle{remark}
\newtheorem*{remark}{Remark}

\title{Cyclic Triple Covers of Elliptic Curves\\and a Hermitian Modular Fourfold~II:\\Theta Constants and Periods}
\author{NAKANO Ryunosuke\\
	\small\href{mailto:nakano.ryunosuke.i3@elms.hokudai.ac.jp}{\texttt{nakano.ryunosuke.i3@elms.hokudai.ac.jp}}}
\date{}
\begin{document}
\maketitle

\begin{abstract}
	We continue the study of smooth cyclic triple covers of a complex elliptic curve that are branched at four points, where both the elliptic curve and the four branch points vary.
	It is shown in Part~I that the Prym map identifies the coarse moduli space of these covers with the complement of an irreducible divisor in a Hermitian modular fourfold.
	Five Hermitian theta constants give the \(j\)-invariant of the elliptic curve and a modular form of weight \(108\).
	The locus where this form is nonzero is the image of the Prym map.
	With the marking specified in this paper, we express the square of one of these theta constants in terms of the determinant of the \(B\)-period matrix of four specified differentials on the cover.
	The formula also involves the odd Jacobi theta function of the elliptic curve and the theta series of the root lattice \(A_2\).
\end{abstract}

\section{Introduction}
Let \(f\colon C\to E\) be a cyclic triple cover of a complex elliptic curve branched at four points, and let \(\sigma\) be a generator of its deck group.
The Prym variety \(P=(\ker\Nm_f)^0\) carries the automorphism \(\rho=\sigma^*|_P\) of order three and the polarization \(\lambda\) induced by the principal polarization of \(\Jac(C)\).
The local monodromy of \(f\) at a branch point is \(\sigma^m\) for some \(m\in\{1,2\}\), and we call \(m\) the exponent of the branch point. Two of the branch points, \(p_1\) and \(p_2\), have exponent one, and the other two, \(q_1\) and \(q_2\), have exponent two.
We set \(D_1=[p_1]+[p_2]\) and \(D_2=[q_1]+[q_2]\).
The cover is specified by a cube root \(L\) of \(\OO_E(D_1+2D_2)\).
The fourfold \(P\) has polarization type \((1,1,1,3)\), and the periods of \((P,\lambda,\rho)\) lie in the Hermitian symmetric domain \(I_{2,2}\).
Let \(\HH\) be the coarse moduli space of these covers with a chosen generator, where the points of \(D_1\) and those of \(D_2\) are not ordered.
The Prym map \(\PPm\colon \HH\to\AAp=\Gamma\backslash I_{2,2}\) sends a cover to the isomorphism class of \((P,\lambda,\rho)\), where \(\Gamma\) is the unitary group of the Hermitian lattice over \(\ZZ[\omega]\) in Section~\ref{sec:spaces} and \(\omega=(-1+\sqrt{-3})/2\).

It is shown in \cite[Thm.~A]{PartI} that the Prym map induces an isomorphism from \(\HH\) onto the complement \(\AAp-D_9\) of an irreducible divisor \(D_9\), and that the closure of \(D_9\) in the Baily--Borel compactification \(\AAp^*\) is \(\AAp^*-\PPm(\HH)\).
By \cite[Thm.~B]{PartI}, on a dense open subset of \(\HH\), three points \(V_0,V_1,V_2\) of the dual projective plane recover \(E\) as a Hesse cubic \(E_k\) together with the cover. The coordinates of these points are values of theta functions on \(P\).

The parameter \(k\) of \(E_k\) is also given by Hermitian modular forms.
It is shown in \cite[arXiv v3, Thm.~4.1, p.~17]{NS} that the inverse of the period map for a family of lattice-polarized K3 surfaces with period domain \(I_{2,2}\) is expressed in terms of Burkhardt invariants of five Hermitian theta constants.
In Section~\ref{sec:five}, we show that, at the period of the Prym variety of a cover in \(\HH\), the five Hermitian theta constants of \cite[Thm.~8(a), p.~265]{DK} determine the parameter \(k\) of \(E\).
In particular, on the image of \(\HH\), the \(j\)-invariant of \(E\) is a ratio of modular forms on \(\AAp\).
The denominator of \(j(E)\) is a modular form with respect to \(\Gamma\), and it is nonzero exactly at the periods of smooth covers.

\begin{mainthm}\label{th:equation}
	Let \(U\) and \(V\) be the homogeneous polynomials of degree nine in the five Hermitian theta constants of Section~\ref{sec:five} given by \eqref{eq:UV}. We set \(G_{108}=V^3(U^3-V^3)^3\). With weights as in Section~\ref{sec:five}, \(G_{108}\) is a modular form of weight \(108\) and trivial character with respect to the unitary group \(\Gamma=\mathrm U(H,\ZZ[\omega])\), where \(H\) is the Hermitian form of the integral lattice of Section~\ref{sec:spaces}. As a rational function, the \(j\)-invariant of \(E\) is
	\[
		j(E)=\frac{27U^3(U^3+8V^3)^3}{G_{108}} .
	\]
	The zero divisor of \(G_{108}\) in \(\AAp\) has support \(D_9\), and \(\HH\) is the open subset \(D_+(G_{108})\) of \(\AAp^*\) on which \(G_{108}\) is nonzero.
\end{mainthm}

Theorem~\ref{th:equation} and \cite[Thm.~B]{PartI} use only ratios of theta values.
To relate the theta constants to the periods themselves, we determine the square of a Hermitian theta constant, including its scalar factor.
The classical hyperelliptic Thomae formula concerns the theta constant for a partition of the branch points into two sets of equal size.
It expresses the eighth power of this theta constant in terms of differences of branch points and the determinant of a matrix of periods \cite[Thm.~3.2.3, p.~43]{deJong}.
It is shown in \cite[v2, Thm.~6.2(1), p.~16]{MT10} that the sixth powers of certain theta constants of cyclic triple covers of \(\PP^1\) are expressed in terms of two quantities.
These are products of differences of branch points and the cube of the determinant of the \(B\)-period matrix.
Theorem~\ref{th:period-formula} gives an analogue for cyclic triple covers of elliptic curves.
In our formula, the differences of branch points with the same exponent enter through the odd Jacobi theta function of \(E\).
The cube root \(L\) enters through the theta series of the three cosets of the root lattice \(A_2\) in \(A_2^\vee\). These series come from the three line bundles in the decomposition of \(f_*\OO_C(T)\), where \(T\) is the sum of the four ramification points.
The ratio of the series for \(A_2\) to the series for either nonzero coset determines the pair \(\{a,-a\}\) with \(a=L(-D_2)\in\Pic^0(E)\) as in \cite[Thm.~B]{PartI}, and the series for \(A_2\) itself enters the following formula.

\begin{mainthm}\label{th:period-formula}
	Let a smooth cover and its marking be given by a point of the universal cover \(\widetilde{\mathcal U_{\rm sm}}\) of the configuration space in Section~\ref{sec:smooth-elliptic}. We have \(E=\CC/(\ZZ\tau_E+\ZZ)\), and the complex numbers \(p_1\), \(p_2\), \(q_1\), \(q_2\) and \(a\) are as in Section~\ref{sec:smooth-elliptic}. The images of \(p_1\), \(p_2\), \(q_1\) and \(q_2\) in \(E\) are pairwise distinct. Let \(W\in I_{2,2}\) represent the marked polarized Prym variety. We set \(A_2=(1,1,1)^\perp\cap\ZZ^3\) and \(\mathbf d=(0,1,-1)\). With the period matrix \(P_{B,0}\) of \eqref{eq:smooth-period-block}, the odd Jacobi theta function \(\vartheta_{11}(\,\cdot\,,\tau_E)\) and the theta series \(\vartheta_{A_2}\) of Section~\ref{sec:smooth-a2}, the Hermitian theta constant \(\Theta_0\) of Section~\ref{sec:five} satisfies
	\[
		\Theta_0(W)^2=-\frac{\det P_{B,0}}{3(2\pi)^2}\,
		\vartheta_{11}(p_1-p_2,\tau_E)\,\vartheta_{11}(q_1-q_2,\tau_E)\,
		\vartheta_{A_2}(a\mathbf d,\tau_E)^2.
	\]
	If \(a\) or \(2a\) belongs to the period lattice of \(E\), we use in this formula the holomorphic extension of the determinant obtained by the column operations in Section~\ref{sec:smooth-elliptic}.
\end{mainthm}

The lines defined by \(V_0,V_1,V_2\) underlie both theorems of this paper.
In the proof of Theorem~\ref{th:equation}, the five Hermitian theta constants give the coefficients of two of these lines.
The proof of Theorem~\ref{th:period-formula} compares the theta sections that give these lines with elliptic theta functions, and this comparison determines the value of \(\Theta_0(W)^2\) rather than a ratio.

\section{Cyclic Covers and Prym Varieties}\label{sec:spaces}
In this section, we recall from \cite[\S2]{PartI} the construction of \(\HH\) and the Prym map \(\PPm\), and the cycles and the period matrix \(\tau_\theta\) used for the theta functions.

\par\smallskip\noindent\textbf{Notation and conventions.}
For a polarized abelian variety of dimension \(g\), we take a basis \(\gamma=\Transpose{(A_1,\ldots,A_g,B_1,\ldots,B_g)}\) of the first homology with integral coefficients as a column and a basis \(\eta=(\eta_1,\ldots,\eta_g)\) of holomorphic differentials as a row.
For a polarization of type \(\Delta=\diag(d_1,\ldots,d_g)\), we choose the basis so that the alternating form of the polarization has the following pairings and matrix
\[
	A_j\cdot B_k=-d_j\delta_{jk},\qquad \mathcal J_\Delta=\begin{pmatrix}0&-\Delta\\ \Delta&0\end{pmatrix}.
\]
The period matrix \(\Pi\) with entries \(\Pi_{jk}=\int_{\gamma_j}\eta_k\) has \(2g\) rows. By the Riemann bilinear relations, the lower block of \(\Pi\) is invertible. We normalize this block to the identity matrix \(I_g\) of size \(g\) and denote the resulting matrix again by \(\Pi\). An identity matrix whose size is clear is also denoted by \(I\). Then we have \(\Pi=\binom{\tau}{I_g}\) with \(\Delta^{-1}\tau\in\mathfrak S_g\), where \(\mathfrak S_g\) denotes the Siegel upper half-space of degree \(g\).
A change \(\gamma'=M\gamma\) of such a basis satisfies
\[
	M\mathcal J_\Delta\Transpose M=\mathcal J_\Delta.
\]
For \(M=\left(\begin{smallmatrix}A_M&B_M\\C_M&D_M\end{smallmatrix}\right)\), we have \(M\Pi=\binom{A_M\tau+B_M}{C_M\tau+D_M}\), and the normalization of the lower block of \(M\Pi\) replaces \(\tau\) by \((A_M\tau+B_M)(C_M\tau+D_M)^{-1}\).

\subsection{Covers with a chosen generator}

Let \(f\colon C\to E\) be a cyclic triple cover branched at four points, and let \(\sigma\) be a generator of its deck group. We denote the exponents of the four branch points by \(m_j\in\{1,2\}\). We lift the two standard generators of \(\pi_1(E)\) to the fundamental group of \(E\) minus the four branch points. The commutator of these lifts is a product of loops about the four branch points. Since the deck group is abelian, the monodromy sends this commutator to the identity, and hence we have \(\prod_j\sigma^{m_j}=1\). Since \(\sigma\) has order three and \(m_j\in\{1,2\}\), we have \(3\mid\sum m_j\) and \(4\le\sum m_j\le8\). Hence we have \(\sum_jm_j=6\), and there are two branch points of each exponent. We denote the sums of the points of exponents one and two by \(D_1=[p_1]+[p_2]\) and \(D_2=[q_1]+[q_2]\), respectively. Since \(\deg(D_1+2D_2)=6\) and multiplication by three on \(\Pic^0(E)\) is surjective, the cube roots of \(\OO_E(D_1+2D_2)\) exist.

\begin{definition}
	An object consists of a smooth projective curve \(E\) of genus one, divisors \(D_1\) and \(D_2\) on \(E\), a line bundle \(L\) on \(E\) and an isomorphism \(\phi\colon L^{\otimes3}\simeq\OO_E(D_1+2D_2)\). Here \(D_1\) and \(D_2\) are sums of two points, and these four points are distinct.
	Let \(s\) be the section of \(L^{\otimes3}\) that \(\phi\) identifies with the canonical section of \(\OO_E(D_1+2D_2)\). The normalization of the curve \(w^3=s\) in the total space of \(L\) is the cover \(f\colon C\to E\), and the generator \(\sigma\) is given by \(\sigma^*w=\omega w\).
	An isomorphism of objects is an isomorphism of the base curves taking each divisor and the cube root to its counterpart, together with an equivariant isomorphism of the covers over this isomorphism of the base curves.
\end{definition}
This is \cite[Def.~2.1]{PartI}.
If \(\phi'=c\phi\) with \(c\in\CC^\times\), then the section \(s\) becomes \(c^{-1}s\), and for any cube root of \(c^{-1}\), the multiplication of \(w\) by this cube root equivariantly identifies the covers given by the two equations.
An object carries neither an origin nor an ordering of the points of either \(D_1\) or \(D_2\). For the canonical section \(s_{D_2}\) of \(\OO_E(D_2)\), the section \(w'=w^2/f^*s_{D_2}\) of the pullback of \(L^2(-D_2)\) satisfies \((\sigma^{-1})^*w'=\omega w'\), and \(\Div(s^2/s_{D_2}^3)=2D_1+D_2\) gives \((L^2(-D_2))^{\otimes3}\simeq\OO_E(2D_1+D_2)\). Thus, if we replace \(\sigma\) by \(\sigma^{-1}\), then \(D_1\) and \(D_2\) are interchanged and the cube root becomes \(L^2(-D_2)\).

We temporarily choose \(q_1\) as the origin, identify \(E=\Pic^0(E)\) by the Abel map with base point \(0\), and set \(a=L(-D_2)\) and \(b_j=p_1-q_j\).
Since \(L^3\simeq\OO_E(D_1+2D_2)\), we have \(3a=p_1+p_2-q_2\) in the group law of \(E\). Hence we have
\begin{equation}\label{eq:recover}
	q_1=0,\quad p_1=b_1,\quad q_2=b_1-b_2,\quad p_2=3a-b_2,\quad
	L=\OO_E(D_2)\otimes\OO_E([a]-[0]).
\end{equation}
Let \(\mathcal E\to Y(3)\) be the universal elliptic curve over the connected modular curve \(Y(3)\) of full symplectic level three. For covers with a full symplectic level structure of level three on \(E\) and an ordering of each pair of branch points with the same exponent, the coordinates \((a,b_1,b_2)\) lie in \(\mathcal E^3_{/Y(3)}\). Then \eqref{eq:recover} and its inverse identify the space of these covers with the open subset \(S\) of \(\mathcal E^3_{/Y(3)}\) on which the four points \(q_1\), \(p_1\), \(q_2\) and \(p_2\) given by \eqref{eq:recover} are pairwise distinct. Since the projection of \(\mathcal E^3_{/Y(3)}\) to the irreducible curve \(Y(3)\) is smooth and open with irreducible fibers, the nonempty open subset \(S\) is smooth of dimension \(1+3\) and irreducible by \cite[Prop.~3.24, p.~76]{GW}. The changes of the basis of \(E[3]\) and of the orderings give
\[
	S\longrightarrow S/(\mathrm{SL}_2(\FF_3)\times\mathrm{Sym}_2\times\mathrm{Sym}_2)=\HH .
\]
The interchange of \(p_1\) and \(p_2\) and that of \(q_1\) and \(q_2\) send \((b_1,b_2)\) to \((3a-b_2,3a-b_1)\) and \((b_2,b_1)\), respectively, and fix \(a\). For the second interchange, the new origin is the old \(q_2\), and we have \((p_1-q_2)-(q_j-q_2)=p_1-q_j\) in the original group law.
We use this finite quotient as the coarse moduli space \(\HH\) throughout, and we denote the group \(\mathrm{SL}_2(\FF_3)\times\mathrm{Sym}_2\times\mathrm{Sym}_2\) by \(H_S\). The space \(S=\Spec R\) is affine \cite[proof of Lemma~5.2]{PartI}, and so is \(\HH=S/H_S=\Spec R^{H_S}\), where \(R^{H_S}\) is a finitely generated \(\CC\)-algebra by \cite[Prop.~1.1(i), pp.~1--2]{Mustata}. Since \(S\) is smooth, \(R\) is normal. Hence the invariant ring \(R^{H_S}\) is also normal. Thus \(\HH\) is a normal separated irreducible variety of finite type. Two points of \(S\) with isomorphic covers differ by a change of the basis of \(E[3]\) and by relabeling the branch points, and the isomorphism of the covers rescales \(w\) in \(w^3=s\). Since \(H_S\) is finite, the points of \(\HH\) are the orbits of \(H_S\) on \(S(\CC)\). Thus the map sending a point of \(S\) to its cover induces a bijection from \(\HH(\CC)\) onto the set of isomorphism classes of covers with a chosen generator.

\begin{definition}
	We set \(P=(\ker\Nm_f)^0\) and \(\rho=\sigma^*|_P\). For the inclusion \(i\colon P\hookrightarrow\Jac(C)\), we set \(\lambda=i^\vee\lambda_{\Jac(C)}i\). A point of \(\AAp\) is an isomorphism class of triples \((P,\lambda,\rho)\). An isomorphism between two such triples is an isomorphism of abelian varieties \(u\colon P\to P'\) satisfying \(u^\vee\lambda'u=\lambda\) and \(u\rho=\rho'u\). We require that \(\rho^2+\rho+1=0\) and \(\rho^\vee\lambda\rho=\lambda\), that \(\lambda\) have type \((1,1,1,3)\), and that the eigenvalues \(\omega\) and \(\bar\omega\) of \(\rho\) on \(T_0P\) each have multiplicity two.
\end{definition}
This is \cite[Def.~2.2]{PartI}.

\begin{lemma}\label{lem:prym-polarization}
	Let \(f\colon C\to E\) be the cyclic triple cover given by \((E,D_1,D_2,L,\phi)\), with the chosen generator \(\sigma\). The kernel of \(\Nm_f\) is connected and equals \(P\), and the polarization on \(P\) has type \((1,1,1,3)\) with kernel \(f^*E[3]\). We set \(M=L\) and \(N=L^2(-D_2)\). A trivialization of \(\omega_E\) identifies the \(\bar\omega\)- and \(\omega\)-eigenspaces of \(\sigma^*\) on \(H^0(C,\omega_C)\) with \(H^0(E,M)\) and \(H^0(E,N)\), respectively, and both spaces have dimension two.
\end{lemma}
This is \cite[Lemma~2.3]{PartI}.

\begin{definition}
	The integral lattice \(\Lambda\) is \(\ZZ[\omega]^4\) with the Hermitian form \(H\) and the alternating form \(e\) given by
	\[
		H=(1)\oplus(-1)\oplus
		\begin{pmatrix}0&1-\omega\\1-\bar\omega&0\end{pmatrix},\qquad
		e(x,y)=2\Im(\Transpose{\bar x}Hy)/\sqrt3 .
	\]
\end{definition}
This is \cite[Def.~2.4]{PartI}.
To compare \(H\) with intersection numbers, we express the Hermitian form \(h(x,y)=\Transpose{\bar x}Hy\) on \(\Lambda\) in terms of \(e\). For \(x\) and \(y\) in \(\Lambda\), we have \(h(x,y)\in\ZZ[\omega]=\ZZ\oplus\ZZ\omega\), since the entries of \(H\) lie in \(\ZZ[\omega]\). Comparison of the coefficients of \(\omega\) in \(h(x,y)\) and in \(h(x,\omega y)=\omega h(x,y)\) with the definition of \(e\) gives
\[
	h(x,y)=e(x,\omega y)+(1+\omega)e(x,y).
\]
We give \(H_1(P,\ZZ)\) the structure of a \(\ZZ[\omega]\)-module by letting \(\omega\) act as \(r=\sigma_*^{-1}\). On classes of divisors of degree zero on \(C\), the pullback \(\sigma^*\) sends the class of each divisor to the class of its image under \(\sigma^{-1}\). Thus we have \(\rho_*=r\) on \(H_1(P,\ZZ)\subset H_1(C,\ZZ)\). In Section~\ref{sec:marking}, we parametrize the periods of \((P,\lambda,\rho)\) by the plane in \(\CC^4\) on which \(H\) is negative definite and which is annihilated by the \(\omega\)-eigenspace of \(\rho^*\) on \(H^{1,0}(P)\). The period domain is
\[
	I_{2,2}=\{V\in\Gr(2,\CC^4):h|_V<0\},\qquad \dim_\CC I_{2,2}=2(4-2)=4 .
\] We set \(\Gamma=\mathrm U(H,\ZZ[\omega])\). In a basis of \(\CC^4\) in which \(H\) is \(\diag(1,1,-1,-1)\), we have
\[
	I_{2,2}\simeq\mathrm U(2,2)/(\mathrm U(2)\times\mathrm U(2)).
\]
This domain is connected and smooth. The group \(\Gamma\) is discrete in \(\mathrm U(H,\CC)\), and the stabilizer of a negative plane is conjugate to the compact subgroup \(\mathrm U(2)\times\mathrm U(2)\). Hence \(\Gamma\) acts properly discontinuously on \(I_{2,2}\) with finite stabilizers by \cite[Props.~2.4--2.5, pp.~26--27]{MilneMF}, and \(\AAp=\Gamma\backslash I_{2,2}\) is irreducible and normal. The algebraic structure on \(\AAp\) is that of the component parametrizing the triples \((P,\lambda,\rho)\), or equivalently that of the interior of the Baily--Borel compactification \(\AAp^*\) \cite[Thm.~10.11, p.~523]{BB}.
A family of covers over \(S\) gives a period map \(S\to\AAp\), which descends to the Prym map \(\PPm\colon\HH\to\AAp\) \cite[\S2.1]{PartI}.

\subsection{Integral cycles and periods of holomorphic differentials}\label{sec:marking}

We recall the cycles of \cite[\S2.3]{PartI}. They fix the marking used for the theta functions in Sections~\ref{sec:part-one} and~\ref{sec:five} and for the periods in Section~\ref{sec:smooth-periods}.
We take \(E=\CC/(\ZZ\tau_E+\ZZ)\) with \(\tau_E\in\sqrt{-1}\mathbb R_{>0}\), and represent the branch points by real numbers \(0<p_1<q_1<p_2<q_2<1\). We cut \(E\) along \([p_1,q_1]\) and \([p_2,q_2]\), and we glue three copies of the cut curve. We number the three sheets by \(j\in\ZZ/3\) so that \(\sigma\) maps sheet \(j\) to sheet \(j+1\). Along both cuts, the upper bank of sheet \(j\) is glued to the lower bank of sheet \(j-1\). Since a positively oriented loop about \(p_k\) crosses the cut \([p_k,q_k]\) upward and a positively oriented loop about \(q_k\) crosses it downward, the local monodromies about \(p_k\) and \(q_k\) are \(\sigma\) and \(\sigma^{-1}\), respectively. Let \(\tilde I_1,\ldots,\tilde I_5\) be the lifts to sheet \(0\) of the following oriented segments approached from above:
\[
	[p_1,q_1],\quad[q_1,p_2],\quad[p_2,q_2],\quad[q_2,p_1+1],\quad[q_2,p_1+1+\tau_E].
\]
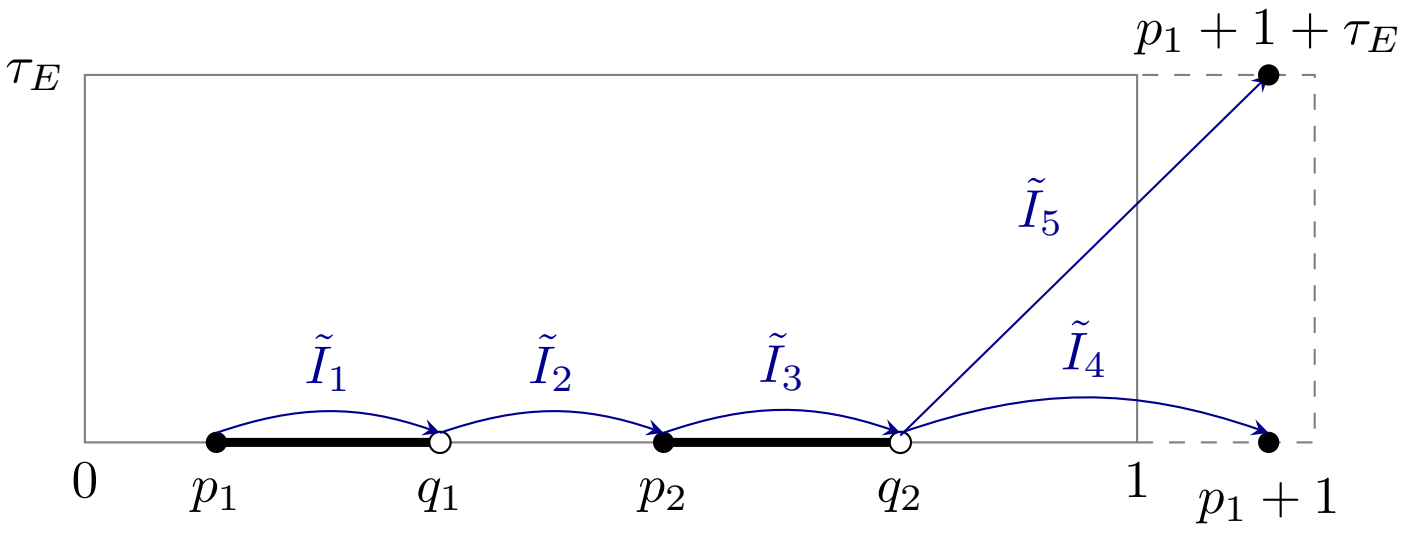
\begin{figure}[htbp]
	\centering
	\begin{tikzpicture}[x=0.87cm,y=0.9cm,>=stealth,font=\small]
		\draw[gray] (0,0) rectangle (8,2.7);
		\draw[gray,dashed] (8,0)--(9.35,0)--(9.35,2.7)--(8,2.7);
		\draw[line width=1.7pt] (1,0)--(2.7,0) (4.4,0)--(6.2,0);
		\foreach \x/\lab in {1/p_1,4.4/p_2,9/{p_1+1}}
		{\fill (\x,0) circle(2pt) node[below=3pt]{\(\lab\)};}
		\foreach \x/\lab in {2.7/q_1,6.2/q_2}
			{\draw[fill=white] (\x,0) circle(2pt) node[below=3pt]{\(\lab\)};}
		\foreach \a/\b/\lab in {1/2.7/1,2.7/4.4/2,4.4/6.2/3,6.2/9/4}
			{\draw[->,blue!55!black] (\a,.07) to[bend left=19] node[above]{\(\tilde I_{\lab}\)} (\b,.07);}
		\draw[->,blue!55!black] (6.2,.05)--(9,2.7) node[midway,above left]{\(\tilde I_5\)};
		\fill (9,2.7) circle(2pt) node[above]{\(p_1+1+\tau_E\)};
		\node[below] at (0,0){\(0\)};\node[below] at (8,0){\(1\)};
		\node[left] at (0,2.7){\(\tau_E\)};
	\end{tikzpicture}
	\caption{The four branch points are represented by real numbers between \(0\) and \(1\). Heavy intervals are cuts. Filled and open points are branch points of exponents one and two, respectively. Horizontal arrows are displaced upward to indicate the side from which the segments are approached. The dashed strip repeats the left side of the period parallelogram.}
	\label{fig:intervals}
\end{figure}

Figure~\ref{fig:intervals} shows these segments approached from above on the same sheet.
We set \(c'_j=(1-\sigma_*)\tilde I_j\) and \(c_j=(1-\sigma_*^{-1})\tilde I_j\).
Since \(f\) is totally ramified over the endpoints of these segments, the chains \(c'_j\) and \(c_j\) are closed curves on \(C\).
We define cycles \(e_1,\ldots,e_4\) on \(C\) by
\[
	\begin{aligned}
		e_1&=c_1-c_2,&e_2&=c_1+rc_2,&
		e_3&=-\sigma_*(c'_2+c'_4),&
		e_4&=-r(c'_5-c'_4).
	\end{aligned}
\]
We fix \(s_*\in(q_2,p_1+1)\) and a small \(t_*>0\).
	The vertical loop \(\Re x=s_*\) and the horizontal loop \(\Im x=t_*\) miss the cuts, and hence they have trivial monodromy.
	We denote the lifts of the horizontal and vertical loops to sheet \(j\), oriented in the directions \(1\) and \(\tau_E\), by \(\gamma^{\rm hor}_j\) and \(\gamma^{\rm vert}_j\), respectively, so that \(\sigma_*\gamma^{\rm hor}_j=\gamma^{\rm hor}_{j+1}\) and \(\sigma_*\gamma^{\rm vert}_j=\gamma^{\rm vert}_{j+1}\).
	By \cite[\S2.3]{PartI}, we have
\[
	e_3=\gamma^{\rm hor}_2-\gamma^{\rm hor}_1,\qquad
	e_4=\gamma^{\rm vert}_0-\gamma^{\rm vert}_2,
\]
and the intersection numbers are given by
\[
	(e_j\cdot e_k)=0_2\oplus\begin{pmatrix}0&-1\\1&0\end{pmatrix},\qquad
	(e_j\cdot re_k)=\diag(1,-1)\oplus\begin{pmatrix}0&2\\1&0\end{pmatrix}.
\]
With \(e\) given by the intersection pairing and \(\omega\) acting by \(r\), the matrix of pairings of \(h\) on the ordered cycles \(e_1,\ldots,e_4\) is \(H\). For the cycles
\[
	(A_j)=(re_1,-re_2,-e_4,-(2+r)e_4),\qquad
	(B_j)=(e_1,e_2,e_3,(r-1)e_3),
\]
we have \(A_j\cdot A_k=B_j\cdot B_k=0\) and \((A_j\cdot B_k)=-\Delta\), where \(\Delta=\diag(1,1,1,3)\). These cycles form a symplectic basis of \(H_1(P,\ZZ)\) for the polarization of type \((1,1,1,3)\), and \(e_1,\ldots,e_4\) form a \(\ZZ[\omega]\)-basis of \(H_1(P,\ZZ)\) in which \(h\) has the matrix \(H\) \cite[\S2.3]{PartI}. We take a point of the space \(S\) of Section~\ref{sec:spaces} over one of the covers constructed in this subsection, with some level structure and orderings. We fix an isomorphism of this cover with the fiber of the family over \(S\) of \cite[\S2.1]{PartI} at this point. The first homology groups of the Prym varieties of this family form a local system on \(S\), and we transport these cycles along paths in \(S\) in this local system. The resulting marking is single-valued on the universal cover of \(S\).

For \(\mathbf x=\Transpose{(x_1,x_2,x_3,x_4)}\) in the coordinates with respect to \(e_1,\ldots,e_4\), we define the matrix \(C_H\) by the first formula of the following display. Then \(C_H\) satisfies the second formula:
\[
	\begin{gathered}
		C_H\mathbf x=\Transpose{\bigl(x_1,(x_3+(1-\omega)x_4)/\sqrt2,\ x_2,(x_3-(1-\omega)x_4)/\sqrt2\bigr)},\\
		C_H^*\diag(I_2,-I_2)C_H=H .
	\end{gathered}
\]
We write the eight cycles \(A_1,\ldots,A_4,B_1,\ldots,B_4\) as columns of coordinates with respect to \(e_1,\ldots,e_4\), with \(r\) acting as the scalar \(\omega\), and we set \(Y=\binom{Y_+}{Y_-}=C_H[A_1\,\cdots\,A_4\,B_1\,\cdots\,B_4]\). The period matrix \(\tau_\theta\) in the following lemma is the argument of the theta functions in Sections~\ref{sec:part-one} and~\ref{sec:smooth-periods}.
\begin{lemma}
	Let \(Z\in M_2(\CC)\) satisfy \(I-Z^*Z>0\). For the polarized abelian variety corresponding to \(Z\), we write a cycle in the coordinates given by \(C_H\) as a column \(\binom{y_+}{y_-}\) with \(y_\pm\in\CC^2\). The two components of \(y_+-\Transpose Zy_-\), followed by the two components of \(Z\bar y_+-\bar y_-\), are the periods of four holomorphic differentials. The first pair is a basis of the \(\omega\)-eigenspace of \(\rho^*\) on \(H^{1,0}(P)\). The last pair is a basis of its \(\bar\omega\)-eigenspace. With respect to the ordered cycles \(A_1,\ldots,A_4,B_1,\ldots,B_4\), the four differentials have the period matrix
	\[
		\Pi=\binom{\Pi_A}{\Pi_B}=
		\Transpose{\begin{pmatrix}Y_+-\Transpose{Z}Y_-\\ Z\overline{Y_+}-\overline{Y_-}\end{pmatrix}}.
	\]
	The matrix \(\Pi_B\) is invertible, and \(\Pi\Pi_B^{-1}=\binom{\tau}{I_4}\) with \(\tau=\Pi_A\Pi_B^{-1}\). The matrix \(\tau_\theta=\tau\Delta\) is symmetric and has positive definite imaginary part, and its entries are holomorphic in \(Z\).
\end{lemma}
This is \cite[Lemma~2.7]{PartI}.

\section{Results of Part I}\label{sec:part-one}
In this section, we recall the results of \cite[\S\S3--5]{PartI} that we use, without their proofs.

\subsection{Theta sections and lines}\label{sec:torelli}
We set \(J=\Jac(C)\), \(K=\ker\lambda\) and \(T=R_1+R_2+S_1+S_2\), where \(R_k\) and \(S_l\) are the ramification points over \(p_k\) and \(q_l\), respectively. By the Riemann--Hurwitz formula, we have \(K_C\sim f^*K_E+\sum_{x\in T}(3-1)[x]\sim2T\). We set \(\Xi=\OO_J(\Theta_T)|_P\), where \(\Theta_T=\{z\in J:h^0(C,\OO_C(T)\otimes z)>0\}\).
For \(z\in J\), the bundle \(\OO_C(T)\otimes z\) has Euler characteristic zero, and its Serre dual is \(\OO_C(T)\otimes z^{-1}\), since \(K_C\sim2T\). Hence we have \(h^0(C,\OO_C(T)\otimes z)=h^0(C,\OO_C(T)\otimes z^{-1})\).
Let \(W_4\) be the image of the fourth symmetric power of \(C\) in \(\Pic^4(C)\). The divisor \(\Theta_T\) is the translate of \(W_4\) by \(\OO_C(-T)\). By the Riemann singularity theorem \cite[v2, Thm.~A, pp.~1--2]{CMK}, the multiplicity of \(W_4\) at a point \(M\) is \(h^0(C,M)\). Since \(W_4\) and the fourth symmetric power both have dimension four, a general point \(M\) of \(W_4\) has \(h^0(C,M)=1\). Thus \(\Theta_T\) is reduced, and the equality above gives \([-1]^*\Theta_T=\Theta_T\).
\begin{definition}
	For \(\kappa\in K\), a lift of \(\kappa\) of order three to the theta group of \(\Xi\) is called symmetric if the involution of the theta group induced by inversion on \(P\) sends it to its inverse.
\end{definition}
This is \cite[Def.~3.1]{PartI}.
For a lift \(g\) of order three of a nonzero element of \(K\), the involution induced by inversion on \(P\) sends \(g\) to \(cg^{-1}\) for some \(c\in\mu_3\). Since \(\zeta g\) with \(\zeta\in\mu_3\) is symmetric exactly when \(\zeta=c\), each nonzero element of \(K\) has a unique symmetric lift \cite[proof of Lemma~3.2]{PartI}.
\begin{lemma}\label{lem:theta-basis}
	The line bundle \(\Xi\) is the unique symmetric line bundle inducing \(\lambda\) and fixed up to isomorphism by \(\rho^*\).
	For a symplectic basis of \(K=\ker\lambda\), let \(\Psi\) and \(\Upsilon\) be the symmetric lifts of its two vectors to the theta group of \(\Xi\), labeled so that \(\Psi\Upsilon=\omega\Upsilon\Psi\).
	Then \(H^0(P,\Xi)\) has a basis \(s_0,s_1,s_{-1}\), unique up to a common scalar, in which
	\[
		\Psi s_j=\omega^j s_j,\qquad \Upsilon s_j=s_{j+1},\qquad j\in\ZZ/3.
	\]
\end{lemma}
This is \cite[Lemma~3.2]{PartI}.
We fix a symplectic basis of \(K\) and the basis \(s_0,s_1,s_{-1}\) of Lemma~\ref{lem:theta-basis}. For a point \(d\) of \(P\) outside the common zero locus \(\Bs(\Xi)\) of \(s_0,s_1,s_{-1}\), we set \(\ell(d)=[s_0(d):s_1(d):s_{-1}(d)]\). By the following lemma, \(\ell(d)\) gives the coefficients of a line in the plane of the embedding of \(E\) by \(|3[0]|\). This line is also denoted by \(\ell(d)\).
\begin{lemma}\label{lem:theta-pullback}
	Let \(\mu\colon E\times P\to J\) be the isogeny \((z,d)\mapsto f^*z+d\). The pullback \(\mu^*\OO_J(\Theta_T)\) is \(\OO_E(3[0])\boxtimes\Xi\). Under an identification of \(H^0(E,\OO_E(3[0]))\) with \(H^0(P,\Xi)^\vee\) that is equivariant for the theta groups, let \(X_0,X_1,X_2\) be the basis dual to \(s_0,s_1,s_{-1}\), respectively. Then the pullback of a section with divisor \(\Theta_T\) is a nonzero scalar multiple of \(\sum_\nu X_\nu\otimes s_\nu\). For \(d\notin \Bs(\Xi)\), the coefficients \(\ell(d)\) therefore define a line in the plane of the embedding of \(E\) by \(|3[0]|\).
\end{lemma}
This is \cite[Lemma~3.3]{PartI}.
\begin{lemma}\label{lem:intersection}
	For \(u_{kl}\in E\) with \(3u_{kl}=p_k-q_l\), we set \(d_{kl}=[R_k-S_l]-f^*u_{kl}\). The points \(0\) and \(d_{kl}\) lie outside \(\Bs(\Xi)\), and the intersection divisors of the lines \(\ell(0)\) and \(\ell(d_{kl})\) with \(E\) are
	\begin{align}
		\ell(0)\cdot E&=[0]+[a]+[-a],\label{eq:axis}\\
		\ell(d_{kl})\cdot E&=[u_{kl}]+[u_{kl}-a]+[a-2u_{kl}].\label{eq:chord}
	\end{align}
\end{lemma}
This is \cite[Lemma~3.4]{PartI}.
\begin{lemma}\label{lem:hesse-embedding}
	In the coordinates \(X=\Transpose{(X_0,X_1,X_2)}\) dual to the basis of Lemma~\ref{lem:theta-basis}, the image of \(E\) under \(|3[0]|\) has the equation \(X_0^3+X_1^3+X_2^3=3kX_0X_1X_2\) for some \(k\in\CC\) with \(k^3\ne1\). The point \(0\in E\) maps to \(O=(0:1:-1)\), and the line \(X_1=X_2\) cuts out on the cubic the three nonzero points of order two.
\end{lemma}
This is \cite[Lemma~3.6]{PartI}.
We denote the cubic of Lemma~\ref{lem:hesse-embedding} by \(E_k\).

\subsection{Theta series and three lines}\label{sec:inverse}
We use the marking of Section~\ref{sec:marking} and the basis of differentials with period matrix \(\Pi_\theta=\binom{\tau_\theta}{\Delta}\). For rows \(m=(m_1,\ldots,m_4)\) and \(n=(n_1,\ldots,n_4)\) of integers, the integrals of the differentials over the cycle \(\sum_{j=1}^4(m_jA_j+n_jB_j)\) form the row \(m\tau_\theta+n\Delta\).
\begin{definition}
	For row vectors \(\alpha\), \(\beta\) and \(\zeta\), the theta function with characteristic \([\alpha,\beta]\) is defined by
	\[
		\vartheta_{[\alpha,\beta]}(\zeta,\tau_\theta)=
		\sum_{n\in\ZZ^4+\alpha}
		\exp\!\left(\pi\sqrt{-1} n\tau_\theta\Transpose n+2\pi\sqrt{-1} n\Transpose{(\zeta+\beta)}\right).
	\]
	We set \(\boldsymbol s(z)=(s_0(z),s_1(z),s_{-1}(z))\), where
	\[
		s_j(z)=\vartheta_{[(1/2,1/2,0,j/3),(1/2,1/2,0,0)]}(\Transpose z,\tau_\theta).
	\]
\end{definition}
This is \cite[Def.~3.7]{PartI}.
We set \(\alpha_j=(1/2,1/2,0,j/3)\) and \(\beta=(1/2,1/2,0,0)\). For \(\mathbf l=\tau_\theta m+\Delta n\), with columns \(m\) and \(n\) in \(\ZZ^4\), we reindex the series and obtain
\[
	s_j(z+\mathbf l)=a_{\mathbf l}(z)s_j(z),\qquad
	a_{\mathbf l}(z)=
	e^{-\pi\sqrt{-1}\Transpose m\tau_\theta m-2\pi\sqrt{-1}\Transpose m z+2\pi\sqrt{-1}(\alpha_j\Delta n-\beta m)} .
\]
Since the term \(jn_4\) in \(\alpha_j\Delta n\) is integral, this multiplier is common to the three series, which are therefore sections of one line bundle. We normalize the isomorphism from this line bundle to its pullback by inversion to be the identity on the fiber over \(0\). On the fiber over the class of \(-\mathbf l/2\) in \(P[2]\), this isomorphism acts by
\[
	a_{\mathbf l}(-\mathbf l/2)=(-1)^{\Transpose m\Delta n+(1,1,0,0)(m+n)} .
\]
Modulo two, \(\Transpose m\Delta n+(1,1,0,0)(m+n)\) is a quadratic form in \((m,n)\). It is invariant under \(r\), and the three series are sections of \(\Xi\) \cite[\S3.3]{PartI}.
We complete the square in the exponent of each term of the series for \(s_j\). With the last diagonal entry \((\tau_\theta)_{44}\) of \(\tau_\theta\) and the last entry \(z_4\) of \(z\), this gives
\[
	s_j\bigl(z+\tau_\theta\Transpose{(0,0,0,1/3)}\bigr)=
	e^{-\pi\sqrt{-1}(\tau_\theta)_{44}/9-2\pi\sqrt{-1}z_4/3}\,s_{j+1}(z).
\]
Translation by \(B_4/3\) multiplies \(s_j\) by \(\omega^j\), and we have \(s_j(-z)=s_{-j}(z)\). The classes of \(B_4/3\) and \(A_4/3\) modulo \(\Lambda\) form a basis of \(K\). For this ordered basis, the three series are the sections of Lemma~\ref{lem:theta-basis}, up to a common scalar \cite[\S3.3]{PartI}.
\begin{lemma}\label{lem:three-rows-paths}
	With the marking of Section~\ref{sec:marking} and the ordered basis \(B_4/3,A_4/3\bmod\Lambda\) of \(K\), we use for \(j=1,2\) the path from \(S_j\) to \(R_1\) described as follows. At the base point with real branch points, the path is \(-\tilde I_1\) for \(j=1\) and \(-(\tilde I_1+\tilde I_2+\tilde I_3)\) for \(j=2\). Elsewhere, the path is transported with the marking. The image of this path under \(f\) runs from \(q_j\) to \(p_1\), and we lift it to a path in \(\CC\). The difference between the final and initial points of this lift does not depend on the lift. Let \(u_{1j}\in E\) be the class of one third of this difference. Then the projective coefficients of the lines \(V_0=\ell(0)\) and \(V_j=\ell(d_{1j})\) for \(j=1,2\) are
	\begin{equation}\label{eq:three-rows}
		\begin{aligned}
			V_0&=\boldsymbol s(0),\\
			V_1&=\boldsymbol s\bigl(\Transpose{\Pi_\theta}\Transpose{(1,2,0,0,2,2,0,0)}/3\bigr),\\
			V_2&=\boldsymbol s\bigl(\Transpose{\Pi_\theta}\Transpose{(2,2,0,0,1,2,0,0)}/3\bigr).
		\end{aligned}
	\end{equation}
\end{lemma}
This is \cite[Lemma~3.8]{PartI}.
Since \(s_j(-z)=s_{-j}(z)\), the last two coefficients of \(\ell(0)\) are equal.
\begin{definition}
	We set \(V_0=\ell(0)\) and \(V_j=\ell(d_{1j})\) for \(j=1,2\). When the last two coordinates of \(V_0\) are nonzero, we define \(\alpha\) by \(V_0=(\alpha:1:1)\). For \(j=0,1,2\), the line with these coefficients is also denoted by \(V_j\). For either \(V_1\) or \(V_2\) with coordinates \((x:y:z)\) and \(xyz\ne0\), we set \(\mathfrak h_1=(x^3+y^3+z^3)/(xyz)\) and \(\mathfrak h_2=(x^3y^3+y^3z^3+z^3x^3)/(xyz)^2\).
\end{definition}
This is \cite[Def.~3.9]{PartI}.
\begin{proposition}\label{prop:inverse}
	On a dense open subset of \(\HH\), the three points \(V_0,V_1,V_2\) of the dual projective plane recover the following data. From \(V_0\) and either of the lines \(V_1\) and \(V_2\), we obtain
	\begin{equation}\label{eq:hesse-inverse}
		k=\frac{\mathfrak h_1^2-3\alpha^2\mathfrak h_1+(\alpha^3-4)\mathfrak h_2+9\alpha}
		{3(\alpha^3-\alpha^2\mathfrak h_2+\alpha \mathfrak h_1-1)} .
	\end{equation}
	We take one of the two points of the divisor \(V_0\cdot E_k-[O]\) as \(a\). On \(V_j\cdot E_k\), we take the ordered pair \((u_j,u_j-a)\) of points whose difference is \(a\). We obtain \(E_k\) together with the points and the cube root given by \eqref{eq:recover} with \(b_j=3u_j\).
\end{proposition}
This is \cite[Prop.~3.10]{PartI}.

\subsection{The image of the Prym map}\label{sec:locus}
\begin{definition}
	Let \(X\to\PP^1\) be a cyclic triple cover with a chosen deck generator and three branch points of each exponent. Let \(R\) and \(S\) be two ramification points of \(X\) over branch points with different exponents. We dualize the quotient isogeny of \(\Jac(X)\) by the cyclic group generated by \([R-S]\), and we identify the dual of \(\Jac(X)\) with \(\Jac(X)\) by its principal polarization. We equip the dual of \(\Jac(X)/\langle[R-S]\rangle\) with the pullback of the principal polarization and with the automorphism making the dual isogeny equivariant for the action of the chosen generator on \(\Jac(X)\). Let \(D_9\) be the reduced closure of the resulting points in \(\AAp\).
\end{definition}
This is \cite[Def.~5.1]{PartI}.
\begin{theorem}\label{th:main}
	The Prym map induces an isomorphism of complex algebraic varieties
	\[
		\HH \ \simeq\ \AAp- D_9 .
	\]
	The divisor \(D_9\) is irreducible. Its closure in the Baily--Borel compactification \(\AAp^*\) is \(\AAp^*-\PPm(\HH)\).
\end{theorem}
This is \cite[Thm.~A]{PartI}.
Let \(\overline M_{1,4}\) be the coarse space of stable four-pointed curves of genus one, and let \(Q=\mathrm{Sym}_2\times\mathrm{Sym}_2\) act on it by permuting the points of \(D_1\) and of \(D_2\). We use the compactification \(\overline{\HH}\) of \(\HH\) constructed in \cite[\S5.2]{PartI}. It is the coarse space of the quotient by \(Q\) of a component of the stack of balanced admissible \(\ZZ/3\)-covers of stable four-pointed curves of genus one with ordered branch points. This component contains the covers with smooth base and ordered exponents \((1,1,2,2)\). Here \(Q\) acts on this stack by permuting the same points, and it preserves this component \cite[\S5.2]{PartI}.
\begin{proposition}\label{prop:extended-prym-map}
	The morphism \(\overline{\HH}\to\overline M_{1,4}/Q\) sending a cover to the \(Q\)-orbit of its stable four-pointed base curve is finite. The Prym map extends to a proper surjective morphism \(\overline{\PPm}\colon \overline{\HH}\to\AAp^*\) with \(\overline{\PPm}^{-1}(\PPm(\HH))=\HH\).
\end{proposition}
This is \cite[Prop.~5.3]{PartI}.
If the base of an admissible cover has a separating node, we let \(E\) be its elliptic component, and we let \(X_{\rm tail}\) and \(X_{\rm ell}\) be the covers of the rational tail and of \(E\).
\begin{lemma}\label{lem:ramified-node}
	Suppose that the base curve is irreducible with one node and that the cover is ramified over the node. Then the normalization \(X\) of the covering curve is a connected cyclic triple cover of \(\PP^1\) of genus four with three branch points of each exponent. The two points of \(X\) over the node lie over branch points of exponents one and two, and we denote these two points by \(R\) and \(S\), respectively. Conversely, for such a cover \(X\) and such points \(R\) and \(S\), we identify \(R\) with \(S\) and their images with each other, and we obtain an admissible cover, which can be smoothed equivariantly. The covers \(X\) with such points \(R\) and \(S\) form an irreducible family of dimension three.
\end{lemma}
This is \cite[Lemma~5.7]{PartI}.
The boundary \(\overline{\HH}-\HH\) has a finite stratification according to the map between the dual graphs of the cover and the base, the genera of the components, the marked points and the inertia groups at the nodes \cite[\S5.2]{PartI}.
\begin{proposition}\label{prop:boundary}
	Exactly one stratum \(B_{\rm ram}\) with one node of the base has an image of dimension three in \(\AAp\). On this stratum, the base is irreducible and the cover is totally ramified over the node. The image of this stratum under \(\overline{\PPm}\) is dense in \(D_9\).
\end{proposition}
This is \cite[Prop.~5.10]{PartI}.

\section{Hermitian Modular Forms and the \texorpdfstring{\(j\)}{j}-Invariant}\label{sec:five}

In this section, we prove Theorem~\ref{th:equation}.

\subsection{Five Hermitian theta constants}

We set \(\delta=\omega-\bar\omega\) and \(\mathfrak p=(1-\omega)\ZZ[\omega]\). Then we have
\[
	\delta=\sqrt{-3}=\omega(1-\omega),\qquad
	\mathfrak p=\delta\ZZ[\omega],\qquad
	\ZZ[\omega]/\mathfrak p\simeq\FF_3 .
\]
Since \(\delta^2=-3\), we have \(\mathfrak p^2=(3)\).
To use the theta series and the groups of \cite{FSM}, we work in a sublattice of \(\Lambda\).
In the coordinates with respect to \(e_1\) and \(e_2\), we set \(v=(1,1)\) and \(u=(1+\omega,\omega)\). We also set
\[
	(\mathbf E_1,\mathbf E_2,\mathbf F_1,\mathbf F_2)=(\delta u,e_3,v,-\omega e_4)
\]
and let \(M_s\) be the \(\ZZ[\omega]\)-submodule of \(\Lambda\) with basis \((\mathbf E_1,\mathbf E_2,\mathbf F_1,\mathbf F_2)\). By a direct computation, we have \(h(u,u)=h(v,v)=0\), \(h(u,v)=1\), and \(h(\mathbf E_2,\mathbf F_2)=-\omega(1-\omega)=-\delta=h(\mathbf E_1,\mathbf F_1)\). Thus we have \(H=-\delta\Omega_s\) in this basis, where \(\Omega_s=\left(\begin{smallmatrix}0&I\\-I&0\end{smallmatrix}\right)\). Since \(\det(u,v)=1\), the vectors \(u\), \(v\), \(e_3\) and \(e_4\) form a basis of \(\Lambda\) over \(\ZZ[\omega]\). Hence we have \(\Lambda=M_s+\ZZ[\omega] \mathbf E_1/\delta\), and \(M_s\) has index three in \(\Lambda\). In the basis \((\mathbf E_1,\mathbf E_2,\mathbf F_1,\mathbf F_2)\), every point of \(I_{2,2}\) is the column space of \(\binom{W}{I}\) for a unique complex matrix \(W\) of size two with \((W-W^*)/(2\sqrt{-1})>0\), and we identify the point with \(W\). The rows of \((I,-W)\) span the annihilator of this column space.
\begin{definition}
	We set
	\[
		\Theta_\nu(W)=\sum_{\xi\in\ZZ[\omega]^2+\nu/\delta}
		\exp(2\pi\sqrt{-1}\,\xi^*W\xi),\qquad \nu\in\FF_3^2 .
	\]
	The coset \(\ZZ[\omega]^2+\nu/\delta\) does not depend on the lift of \(\nu\) to \(\ZZ^2\), since \(3/\delta=-\delta\). The bijection \(\xi\mapsto-\xi\) between the cosets for \(\nu\) and \(-\nu\) preserves \(\xi^*W\xi\). Hence \(\Theta_\nu=\Theta_{-\nu}\). We use the following notation for the five Hermitian theta constants of \cite[Thm.~8(a), p.~265]{DK}:
	\[
		(X,Y,x,y,z)=(\Theta_0,\Theta_{(0,1)},\Theta_{(1,0)},\Theta_{(1,1)},\Theta_{(1,-1)}).
	\]
\end{definition}
\begin{definition}
	We set \(G_s=\mathrm U(M_s)\). We define the congruence subgroups of levels \(\mathfrak p\) and \(\mathfrak p^3\) by
	\[
		\begin{gathered}
			G_s(\mathfrak p)=\ker\!\left(G_s\longrightarrow\Aut_{\ZZ[\omega]/\mathfrak p}(M_s/\mathfrak p M_s)\right),\\
			G_s(\mathfrak p^3)=\ker\!\left(G_s\longrightarrow\Aut_{\ZZ[\omega]/\mathfrak p^3}(M_s/\mathfrak p^3 M_s)\right).
		\end{gathered}
	\]
\end{definition}
We also denote \(G_s(\mathfrak p)\) by \(G_s(\delta)\) and \(G_s(1-\omega)\), and \(G_s(\mathfrak p^3)\) by \(G_s(\delta^3)\).
In the basis \((\mathbf E_1,\mathbf E_2,\mathbf F_1,\mathbf F_2)\), the matrix \(J\) of \cite[\S1, p.~820]{FSM} equals \(-\Omega_s\). Hence we have \(H=\delta J\), and, for \(g=\left(\begin{smallmatrix}A&B\\C&D'\end{smallmatrix}\right)\) in this basis, the condition \(g^*Hg=H\) is equivalent to \(g^*Jg=J\). Such an element \(g\) acts on \(W\) by \(W\mapsto(AW+B)(CW+D')^{-1}\), since
\[
	g\binom{W}{I}=\binom{(AW+B)(CW+D')^{-1}}{I}(CW+D') .
\] Hence \(W\) corresponds to the variable \(Z\) of \cite{FSM}. Since \(\sqrt{-3}=\delta\), the kernel of the reduction modulo \(\sqrt{-3}\) in \cite{FSM} is \(G_s(\mathfrak p)\). In the series of \cite[\S3, p.~823]{FSM}, the summation index \(\xi\) runs over \(\ZZ[\omega]^2+\nu/\delta\). The argument of the exponential function is \(2\pi\sqrt{-1}\,\xi^*W\xi\), and the five generators listed in \cite{FSM} are \(X\), \(x\), \(Y\), \(y\) and \(z\), in this order.
In the unnumbered transformation law defining scalar-valued forms in \cite[\S3, p.~823]{FSM}, the five Hermitian theta constants have weight one: for \(g=\left(\begin{smallmatrix}A&B\\C&D'\end{smallmatrix}\right)\in G_s(\mathfrak p)\), their automorphy factor is \(\det(g)\det(CW+D')\). By \cite[Thm.~1, p.~58]{FS} and \cite[Thm.~3.1, p.~823]{FSM}, they are algebraically independent and generate the ring of symmetric forms for \(G_s(\mathfrak p)\), where a form \(f\) is called symmetric if \(f(\Transpose W)=f(W)\).

\begin{lemma}\label{lem:rows}
	With the marking of Section~\ref{sec:marking}, the lines \(V_0\) and \(V_1\) have coordinates \((X:Y:Y)\) and \((x:y:z)\), respectively.
\end{lemma}
\begin{proof}
	Let \(M_0\) be the lattice over \(\ZZ[\omega]\) with basis \((\mathbf a_1,\mathbf a_2,\mathbf F_1,\mathbf F_2)\), where \(\mathbf a_1=\mathbf E_1/\delta\) and \(\mathbf a_2=\mathbf E_2/\delta\).
	We have \(M_0=\Lambda+\ZZ[\omega] \mathbf E_2/\delta\), and \(\Lambda\) has index three in \(M_0\).
	We take \((\omega \mathbf F_1,\omega \mathbf F_2,-\mathbf F_1,-\mathbf F_2)\) as the \(A\)-cycles and \((\mathbf a_1,\mathbf a_2,\omega \mathbf a_1,\omega \mathbf a_2)\) as the \(B\)-cycles of \(M_0\).
	Since \(h(\mathbf a_j,\mathbf F_j)=1\) and \(h(\mathbf a_j,\mathbf F_k)=0\) for \(j\ne k\), the form \(e\) pairs the \(A\)-cycles with the \(B\)-cycles by the matrix \(-I_4\). Since \(H=-\delta\Omega_s\), the form \(e\) vanishes on the subgroup generated by the \(A\)-cycles and on the subgroup generated by the \(B\)-cycles.
	Hence these cycles form a symplectic basis of \(M_0\) for a principal polarization.
	Since \(r(\omega\mathbf F)=-\omega\mathbf F-\mathbf F\) and \(r(\omega\mathbf a)=-\mathbf a-\omega\mathbf a\), the isometry \(r\) preserves each of these two subgroups. Let \(R_A\) and \(R_B\) be the matrices of \(r\) on these subgroups with respect to the \(A\)-cycles and the \(B\)-cycles, respectively. Then we have \(\Transpose{R_A}R_B=I_4\), and hence the quadratic refinement \((m,n)\mapsto\Transpose m n\bmod2\) is invariant under \(r\).
	The inclusion \(\Lambda\subset M_0\) induces an isogeny from \(P\) to the quotient of the universal cover of \(P\) by \(M_0\). By the invariance of the quadratic refinement, \(\rho^*\) fixes the pullback by this isogeny of the symmetric theta line bundle with characteristic zero.
	Since this pullback is symmetric and induces \(\lambda\), it is \(\Xi\) by the uniqueness in Lemma~\ref{lem:theta-basis}.

	Since \(1/\delta=-(1+2\omega)/3\), in the basis \((\omega \mathbf F_1,\omega \mathbf F_2,-\mathbf F_1,-\mathbf F_2,\mathbf a_1,\mathbf a_2,\omega \mathbf a_1,\omega \mathbf a_2)\) of \(M_0\), the vectors \(\mathbf F_1/\delta\) and \(\mathbf F_2/\delta\) are linear combinations of the \(A\)-cycles with the rows of coefficients
	\[
		\varepsilon_1=(-2,0,1,0)/3,\qquad \varepsilon_2=(0,-2,0,1)/3 .
	\]
	For the cycles \(A_4\) and \(B_4\) in the marking of Section~\ref{sec:marking}, we have \(A_4/3=\mathbf F_2/\delta\) and \(B_4/3=\omega^2\mathbf a_2\), and \(B_4/3\) is the linear combination of the \(B\)-cycles with the row of coefficients \(\varepsilon_B=(0,-1,0,-1)\).
	The classes of \(B_4/3\) and \(A_4/3\) modulo \(\Lambda\) form an ordered basis of \(K\). By Lemma~\ref{lem:theta-basis}, up to a common scalar, \(s_0,s_1,s_{-1}\) is the only basis of \(H^0(P,\Xi)\) on which the symmetric lifts of these two classes act by \(s_j\mapsto\omega^js_j\) and \(s_j\mapsto s_{j+1}\), respectively.
	Let \(\tau_0\) be the \(4\times4\) upper block of the normalized period matrix of \(M_0\).
	In the normalized coordinates of \(M_0\), a vector of \(M_0\otimes\mathbb Q\) with rows \((\upsilon,\upsilon')\) of coefficients in the symplectic basis of \(M_0\) corresponds to \(\upsilon\tau_0+\upsilon'\).
	We set \(t_j(\zeta)=\vartheta_{[j\varepsilon_2,0]}(\zeta,\tau_0)\) for \(j=0,1,-1\), with indices modulo three.
	For any row \(\upsilon\) and any integral row \(\upsilon'\), we complete the square and obtain
	\begin{equation}\label{eq:rows-multiplier}
		t_j(\zeta+\upsilon\tau_0+\upsilon')=
		e^{2\pi\sqrt{-1} j\varepsilon_2\Transpose{\upsilon'}}\,
		e^{-\pi\sqrt{-1} \upsilon\tau_0\Transpose \upsilon-2\pi\sqrt{-1} \upsilon\Transpose\zeta}
		\vartheta_{[j\varepsilon_2+\upsilon,0]}(\zeta,\tau_0).
	\end{equation}
	Let \(\gamma=\sum_k(m_kA_k+n_kB_k)\in\Lambda\) have integral rows \((\upsilon,\upsilon')\) in the symplectic basis of \(M_0\).
	Since \(A_4/3\) has rows \((\varepsilon_2,0)\), the relations \(A_4\cdot A_k=0\), \(A_4\cdot B_4=-3\) and \(A_4\cdot B_k=0\) for \(k\ne4\) give \(-\varepsilon_2\Transpose{\upsilon'}=e(A_4/3,\gamma)=-n_4\in\ZZ\).
	Hence the first factor in \eqref{eq:rows-multiplier} is one, and the integral shift \(\upsilon\) of the characteristic only reindexes the sum.
	Thus translation by \(\gamma\) multiplies each \(t_j\) by the multiplier of \(t_0\), the theta function of \(M_0\) with characteristic zero, and these multipliers define the pullback above.
	We fix an isomorphism from this pullback to \(\Xi\), and then \(t_0,t_1,t_{-1}\) represent sections of \(\Xi\).
	Since \(B_4/3\in M_0\), both \(e(B_4/3,\gamma)\) and \(e(A_4/3,\gamma)=-n_4\) are integers for \(\gamma\in\Lambda\).
	Hence translation by \(\varepsilon_B\), and translation by \(\varepsilon_2\tau_0\) followed by multiplication by \(e^{\pi\sqrt{-1}\varepsilon_2\tau_0\Transpose\varepsilon_2+2\pi\sqrt{-1}\varepsilon_2\Transpose\zeta}\), preserve the multipliers of \(\Lambda\) and are lifts of the translations by \(B_4/3\) and \(A_4/3\) to the theta group of \(\Xi\).
	Since \(\varepsilon_2\Transpose{\varepsilon_B}=1/3\), the case \((\upsilon,\upsilon')=(0,\varepsilon_B)\) of \eqref{eq:rows-multiplier} shows that the first operator multiplies \(t_j\) by \(\omega^j\).
	The case \((\upsilon,\upsilon')=(\varepsilon_2,0)\) shows that the second operator takes \(t_j\) to \(t_{j+1}\).
	The sections \(t_0,t_1,t_{-1}\) are nonzero, since the Fourier series of \(t_0\) has constant term one and the second operator permutes them cyclically.
	Since the eigenvalues \(\omega^j\) are distinct and \(h^0(\Xi)=3\), the sections \(t_0,t_1,t_{-1}\) form a basis of \(H^0(P,\Xi)\).
	As in the case of the series in Section~\ref{sec:inverse}, each of these two operators \(\mathcal T\) satisfies \(\mathcal T^3=1\), and the relation \(t_j(-\zeta)=t_{-j}(\zeta)\) gives \([-1]^*\mathcal T([-1]^*)^{-1}=\mathcal T^{-1}\).
	Thus these operators are the symmetric lifts of \(B_4/3\) and \(A_4/3\), and the characterization above gives
	\[
		(t_0,t_1,t_{-1})\in\CC^*(s_0,s_1,s_{-1})
	\]
	as sections of \(\Xi\) at the fixed period and marking, where the factor in \(\CC^*\) depends on the normalizations.

	The isogeny induced by \(\Lambda\subset M_0\) lifts to the identity of the universal cover of \(P\). We fix a basis of the holomorphic differentials on \(P\) and write it as a row.
	Let \(B_\Lambda\) and \(B_0\) be the period matrices of these differentials along the \(B\)-cycles of \(\Lambda\) and \(M_0\), respectively.
	Let \(d\) be a point of \(P\), and let \(z\) be the row of the integrals of these differentials along a path from \(0\) to \(d\). Then the argument of the series \(s_j\) at \(d\) is \(\Transpose{\zeta_\theta}\), and that of the series \(t_j\) is \(\zeta_0\), where
	\[
		\zeta_\theta=zB_\Lambda^{-1}\Delta,\qquad
		\zeta_0=zB_0^{-1}=\zeta_\theta\,\Delta^{-1}B_\Lambda B_0^{-1}.
	\]
	A change of the trivialization on the universal cover multiplies the functions representing sections by a common nowhere vanishing function of the argument.
	Hence, for \(d\notin \Bs(\Xi)\), the proportionality above gives
	\[
		[t_0(\zeta_0):t_1(\zeta_0):t_{-1}(\zeta_0)]
		=[s_0(\Transpose{\zeta_\theta}):s_1(\Transpose{\zeta_\theta}):s_{-1}(\Transpose{\zeta_\theta})],
	\]
	and the lines \(V_0\) and \(V_1\) of \eqref{eq:three-rows} are the values of this point at \(d=0\) and at \(d=d_{11}\), respectively.
	By \eqref{eq:three-rows}, one third of \(A_1+2A_2+2B_1+2B_2\) represents \(d_{11}\). Since \(A_1+2A_2+2B_1+2B_2=(2+r)e_1+(2-2r)e_2\), in the coordinates with respect to \(e_1\) and \(e_2\), this representative is \(((2+\omega)/3,(2-2\omega)/3)=\omega u+(2+\omega)v+\mathbf F_1/\delta\).
	Since \(\omega u+(2+\omega)v\in\Lambda\), the translation of the argument by \(-(\omega u+(2+\omega)v)\) multiplies \(t_0,t_1,t_{-1}\) by a common factor.
	Since \(\mathbf F_1/\delta\) has the row of coefficients \(\varepsilon_1\) on the \(A\)-cycles, we take \((\upsilon,\upsilon')=(\varepsilon_1,0)\) and \(\zeta=0\) in \eqref{eq:rows-multiplier} and obtain
	\[
		t_j(\varepsilon_1\tau_0)=e^{-\pi\sqrt{-1}\varepsilon_1\tau_0\Transpose\varepsilon_1}\vartheta_{[\varepsilon_1+j\varepsilon_2,0]}(0,\tau_0),
	\]
	where the factor multiplying \(\vartheta\) does not depend on \(j\).
	Hence \(V_0\) and \(V_1\) are spanned by the vectors \((\vartheta_{[j\varepsilon_2,0]}(0,\tau_0))_j\) and \((\vartheta_{[\varepsilon_1+j\varepsilon_2,0]}(0,\tau_0))_j\), respectively.

	We obtain bases of the two eigenspaces of \(\rho^*\) on the holomorphic differentials from the rows of \((I,-W)\) applied to the coordinate column in the basis \((\mathbf E_1,\mathbf E_2,\mathbf F_1,\mathbf F_2)\) and from the rows of \((-I,\Transpose W)\) applied to its complex conjugate.
	We evaluate these bases on the \(A\)-cycles and on the \(B\)-cycles, with one cycle per row, and obtain the first factor and the inverse of the second factor of the following product, respectively.
	Since \(\omega-\bar\omega=\delta\), we obtain
	\begin{align*}
		\tau_0&=\begin{pmatrix}-\omega\Transpose W&\bar\omega W\\ \Transpose W&-W\end{pmatrix}
		\left(\delta^{-1}\begin{pmatrix}I&I\\ \omega I&\bar\omega I\end{pmatrix}\right)^{-1}\\
		&=\begin{pmatrix} W+\Transpose W & -\bar\omega W-\omega\Transpose W \\ -\omega W-\bar\omega\Transpose W & W+\Transpose W\end{pmatrix}.
	\end{align*}
	In the theta series with period matrix \(\tau_0\), the summation index is a pair of columns \(m\) and \(n\) in \(\ZZ^2\), and we set \(\xi=m-\bar\omega n\).
	The matrix \(\tau_0\) gives the quadratic term
	\[
		\Transpose{\binom m n}\tau_0\binom m n
		=2\bigl(\Transpose m Wm-\bar\omega\Transpose m Wn
		-\omega\Transpose n Wm+\Transpose n Wn\bigr)=2\xi^*W\xi ,
	\]
	where \(\xi\) takes each value in \(\ZZ[\omega]^2\) exactly once as \(m\) and \(n\) run over \(\ZZ^2\).
	Let \(c\) and \(c'\) be columns in \(\mathbb Q^2\), and let \(\mathbf F=(\mathbf F_1,\mathbf F_2)\). The characteristic \([(\Transpose c,\Transpose{c'}),0]\) corresponds to the vector \(\omega\mathbf Fc-\mathbf Fc'\), and it shifts the summation index \(\xi\) by \(c-\bar\omega c'=\bar\omega(\omega c-c')\).
	For the characteristic \([\varepsilon_k,0]\), the shift has the entry \((-2-\bar\omega)/3=\bar\omega/\delta\) in coordinate \(k\) and zero in the other coordinate.
	Hence the characteristic \(\nu_1\varepsilon_1+\nu_2\varepsilon_2\) with \(\nu_1\) and \(\nu_2\) in \(\{0,1,-1\}\) shifts the summation index by \(\bar\omega\nu/\delta\), where \(\nu=(\nu_1,\nu_2)\).
	Since \(\bar\omega\equiv1\bmod\mathfrak p\), we have \(\ZZ[\omega]^2+\bar\omega\nu/\delta=\ZZ[\omega]^2+\nu/\delta\), and hence
	\[
		\vartheta_{[\nu_1\varepsilon_1+\nu_2\varepsilon_2,0]}(0,\tau_0)=\Theta_\nu(W).
	\]
	For \(V_0\) and \(V_1\), we have \(\nu=(0,j)\) and \(\nu=(1,j)\), respectively, and hence
	\begin{align*}
		V_0 & =(\Theta_0:\Theta_{(0,1)}:\Theta_{(0,-1)})=(X:Y:Y),       \\
		V_1 & =(\Theta_{(1,0)}:\Theta_{(1,1)}:\Theta_{(1,-1)})=(x:y:z).
	\end{align*}
\end{proof}

\subsection{The \texorpdfstring{\(j\)}{j}-invariant}

\begin{definition}
	We set \(\mathfrak s_1=x^3+y^3+z^3\) and \(\mathfrak s_2=(xy)^3+(yz)^3+(zx)^3\). We define forms \(U\) and \(V\) of degree nine by
	\begin{equation}\label{eq:UV}
		\begin{aligned}
			U&=Y^3\mathfrak s_1^2-3X^2Y\mathfrak s_1xyz+(X^3-4Y^3)\mathfrak s_2+9XY^2(xyz)^2,\\
			V&=3(Xx^2-Yyz)(Xy^2-Yxz)(Xz^2-Yxy).
		\end{aligned}
	\end{equation}
\end{definition}

\begin{lemma}\label{lem:marked-ratio}
	With the marking of Section~\ref{sec:marking}, we have \(k=U/V\) as a rational function of the five Hermitian theta constants, and \(U\) and \(V\) are coprime.
	We set \(F=27U^3(U^3+8V^3)^3\) and \(G_{108}=V^3(U^3-V^3)^3\).
	Let \(\pi_\Gamma\colon I_{2,2}\to\AAp\) be the quotient map and let \(j_E\) be the function on \(\HH\) that sends a cover to the \(j\)-invariant of its base curve. On \(\pi_\Gamma^{-1}(\PPm(\HH))\), the pullback of \(j_E\) by \(\PPm^{-1}\circ\pi_\Gamma\) equals \(F/G_{108}\) as a rational function. On the Baily--Borel compactification of \(G_s(\mathfrak p)\backslash I_{2,2}\), no prime divisor is contained in \(\{U=V=0\}\) or in \(\{F=G_{108}=0\}\).
\end{lemma}
\begin{proof}
	With the marking of Section~\ref{sec:marking}, the coordinates of the lines \(V_0\) and \(V_1\) in Lemma~\ref{lem:rows} give \(\alpha=X/Y\), \(\mathfrak h_1=\mathfrak s_1/(xyz)\) and \(\mathfrak h_2=\mathfrak s_2/(xyz)^2\) in the formula for \(k\) in Proposition~\ref{prop:inverse}. Since the five Hermitian theta constants are algebraically independent, \(Yxyz\) is a nonzero rational function. After multiplication by \(Y^3(xyz)^2\), the numerator and the denominator of this formula become \(U\) and \(V\) in \eqref{eq:UV}, respectively. Hence we have \(k=U/V\) as a rational function. Each of the three factors of \(V/3\) is primitive and linear in \(X\) over the other four theta constants, and hence irreducible, and the three factors are distinct. Since the first factor vanishes at \(X=1,Y=x=0,y=z=1\) and \(U=1\) there, the first factor does not divide \(U\) and is coprime to \(U\). By permuting \(x\), \(y\) and \(z\), we see that \(U\) is also coprime to the other two factors.

	In the notation of \cite[\S2, (1), p.~238]{AD}, the Hesse cubic \(E_k\) is the member of the Hesse pencil with parameter \((1:-3k)\). By substituting this parameter into the Weierstrass coefficients \cite[(4) and (5), p.~240]{AD} of \(y^2=x^3+A'x+B'\), we obtain \(4A'^3+27B'^2=108(1-k^3)^3\) and
	\[
		j=1728\cdot\frac{4A'^3}{4A'^3+27B'^2}=\frac{27k^3(k^3+8)^3}{(k^3-1)^3}.
	\]

	By substituting \(U/V\) for \(k\), we obtain \(j(E)=F/G_{108}\), which is the ratio in Theorem~\ref{th:equation}. In particular, the factor \((U^3-V^3)^3\) of \(G_{108}\) comes from the factor \((1-k^3)^3\) of \(4A'^3+27B'^2\). As binary forms in \(U\) and \(V\), the numerator and the denominator of \(j\) have disjoint zero sets on \(\PP^1\): in the coordinate \(k=U/V\), they are \(\{0\}\cup\{k^3=-8\}\) and \(\{\infty\}\cup\{k^3=1\}\), respectively. Thus we have \(U=V=0\) at every common zero of the numerator and the denominator, regarded as polynomials in the five Hermitian theta constants. In \cite[Thm.~1 and its corollary, p.~58]{FS}, the ring of symmetric forms is computed, and the quotient of the Baily--Borel compactification of \(G_s(\mathfrak p)\backslash I_{2,2}\) by the involution \(W\mapsto\Transpose W\) is identified with \(\PP^4\). On this projective space, the locus \(\{U=V=0\}\) has codimension two, since \(U\) and \(V\) are coprime in the polynomial ring generated by the five Hermitian theta constants. The Baily--Borel compactification of \(G_s(\mathfrak p)\backslash I_{2,2}\) maps finitely onto that quotient, and a finite surjective morphism maps each irreducible closed subset onto a closed subset of the same dimension. These yield the last assertion.
\end{proof}

\subsection{Modular forms with respect to the unitary group \texorpdfstring{\(\Gamma\)}{Gamma}}
\begin{definition}
	We set \(\Gamma_s=G_s\cap\Gamma\). Let \(m\) be an integer, let \(f\) be a function on \(I_{2,2}\), and let \(g\) be an element of \(\mathrm{GL}_4(\mathbb Q(\omega))\) satisfying \(g^*\Omega_sg=\Omega_s\) in the ordered basis \((\mathbf E_1,\mathbf E_2,\mathbf F_1,\mathbf F_2)\). Let \(A\), \(B\), \(C\) and \(D'\) be the blocks of size two in \(g=\left(\begin{smallmatrix}A&B\\C&D'\end{smallmatrix}\right)\). We define the slash operator by
	\[
		(f|_m g)(W)=\left(\frac{\det(CW+D')}{\det g}\right)^{-m}
		f\big((AW+B)(CW+D')^{-1}\big).
	\]
\end{definition}
For \(g\in G_s\), the equation \(g^*\Omega_s g=\Omega_s\) reduces to \(\Transpose{\bar g}\Omega_s\bar g=\Omega_s\) over \(\FF_3\), where \(\bar g\) is the reduction of \(g\) modulo \(\mathfrak p\). Thus \(\bar g\in\mathrm{Sp}_4(\FF_3)\) and \(\det\bar g=1\). Since \(g\) is an automorphism of \(M_s\), its determinant is a unit of \(\ZZ[\omega]\) congruent to one modulo \(\mathfrak p\). Since \(\ZZ[\omega]^\times=\{\pm1,\pm\omega,\pm\omega^2\}\) and reduction modulo \(\mathfrak p\) sends \(\omega\) to \(1\), we have \(\det g\in\{1,\omega,\omega^2\}\). Hence if \(3\) divides \(m\), then \((\det g)^m=1\) for every \(g\in G_s\). In this case, for every form \(f\) of weight \(m\) in the polynomial ring generated by the five Hermitian theta constants, the transformation law in \cite[\S3, p.~823]{FSM} gives \(f|_mg=(\det g)^{2m}f=f\) for every \(g\in G_s(\mathfrak p)\). Hence \(U\) and \(V\) are invariant under \(G_s(\mathfrak p)\) in weight \(9\), \(F\) and \(G_{108}\) in weight \(108\), and \(V(U^3-V^3)\) in weight \(36\).

\begin{lemma}\label{lem:group-generators}
	Reduction modulo \(\mathfrak p\) identifies \(\Gamma_s/G_s(\mathfrak p)\) with the stabilizer of \(\ell=\langle \mathbf E_1\bmod\mathfrak p M_s\rangle\) in \(\mathrm{Sp}_4(\FF_3)\).
	The isometry \(w\) of \(\Lambda\) that interchanges \(u\) and \(v\) and fixes \(e_3\) and \(e_4\) lies in \(\Gamma\). We have
	\[
		w^2=1,\qquad [\Gamma:\Gamma_s]=2,\qquad \Gamma=\langle \Gamma_s,w\rangle .
	\]
\end{lemma}
\begin{proof}
	Since \(\Lambda=M_s+\ZZ[\omega] \mathbf E_1/\delta\), we have \(\delta\Lambda=\delta M_s+\ZZ[\omega]\mathbf E_1\), and hence
	\[
		\delta\Lambda\subset M_s\subset\Lambda .
	\]
	By definition, an element of \(G_s\) lies in \(\Gamma_s\) if and only if it preserves \(\Lambda\), and an element of \(\Gamma\) lies in \(\Gamma_s\) if and only if it preserves \(M_s\).
	Since \(\mathfrak p=(\delta)\), the chain gives \(\mathfrak pM_s\subset\delta\Lambda\subset M_s\) and \(\mathfrak p\Lambda\subset M_s\subset\Lambda\).
	In each case, the middle lattice contains the product of \(\mathfrak p\) and the outer lattice.
	Hence an automorphism of the outer lattice preserves the middle lattice if and only if its reduction modulo \(\mathfrak p\) preserves the image of the middle lattice.

	In the first case, the image is the line \(\ell\).
	Since an element of \(G_s\) preserves \(\Lambda\) if and only if it preserves \(\delta\Lambda\), the group \(\Gamma_s\) is the inverse image of the stabilizer of \(\ell\) under the reduction \(G_s\to\mathrm{Sp}_4(\FF_3)\).
	This reduction has kernel \(G_s(\mathfrak p)\) by definition, and it is surjective, since \(G_s\) contains \(\mathrm{Sp}_4(\ZZ)\) and \(\mathrm{Sp}_4(\FF_3)\) is generated by symplectic transvections, which lift to elements of \(\mathrm{Sp}_4(\ZZ)\).
	Thus we obtain the first assertion.

	By \(h(u,u)=h(v,v)=0\), \(h(u,v)=h(v,u)=1\) and the orthogonality of \(u\) and \(v\) to \(e_3\) and \(e_4\), the interchange of \(u\) and \(v\) preserves \(h\).
	Hence \(w\) lies in \(\Gamma\), and \(w^2=1\).

	In the basis of \(\Lambda/\mathfrak p\Lambda\) given by the images of \(e_1,\ldots,e_4\), we have \(H\bmod\mathfrak p=\diag(1,-1,0,0)\).
	Hence the radical of \(H\bmod\mathfrak p\) is spanned by the images of \(e_3\) and \(e_4\).
	In the coordinates with respect to the images of \(e_1\) and \(e_2\), the associated quadratic form on the quotient plane \((\Lambda/\mathfrak p\Lambda)/\rad(H\bmod\mathfrak p)\) over \(\FF_3\) is \(x_1^2-x_2^2=(x_1-x_2)(x_1+x_2)\).
	Since \(u\) and \(v\) are isotropic and form a basis of \(\ZZ[\omega]e_1\oplus\ZZ[\omega]e_2\), the inverse images of the two isotropic lines under the projection \(\pr_{\rm red}\) of \(\Lambda\) onto this plane are
	\[
		M_s=\pr_{\rm red}^{-1}(\FF_3\bar v),\qquad wM_s=\pr_{\rm red}^{-1}(\FF_3\bar u),
	\]
	where bars denote images under \(\pr_{\rm red}\).
	The reduction of each element of \(\Gamma\) preserves \(H\bmod\mathfrak p\).
	Hence it preserves the radical of \(H\bmod\mathfrak p\) and permutes the two isotropic lines of the quotient plane.
	Since \(M_s\) and \(wM_s\) are the inverse images of these lines, \(\Gamma\) permutes these two lattices, and \(w\) exchanges them.
	Since the stabilizer of \(M_s\) in \(\Gamma\) is \(\Gamma_s\), we obtain \([\Gamma:\Gamma_s]=2\) and \(\Gamma=\langle \Gamma_s,w\rangle\).
\end{proof}

\begin{lemma}\label{lem:proportional}
	Let \((\phi_1,\phi_2)\) and \((\psi_1,\psi_2)\) be two pairs of forms with the same automorphy factor for a subgroup of finite index in \(\Gamma\). Suppose that they represent the same rational map to \(\PP^1\) and that, for each pair, its common zero set has codimension at least two in the Baily--Borel compactification of the quotient of \(I_{2,2}\) by this subgroup. Then the two pairs differ by a constant factor.
\end{lemma}
\begin{proof}
	The ratio of corresponding nonzero components is a rational function \(c\) with \(\psi_k=c\phi_k\) for \(k=1,2\). We choose \(m>0\) such that forms of \(m\) times the given weight are sections of a line bundle on the compactification \cite[\S10.10 and Thm.~10.11, pp.~522--523]{BB}. In a local frame at each prime divisor \(D\), we set \(\ord_D\phi_k=m^{-1}\ord_D(\phi_k^m)\), and likewise for \(\psi_k\). Then we have \(\psi_k^m=c^m\phi_k^m\), and the hypothesis on the zero sets gives
	\[
		\ord_D c
		=\min_k\ord_D\psi_k-\min_k\ord_D\phi_k=0 .
	\]
	Since the compactification is normal, on each affine open subset \(\Spec R\), the functions \(c\) and \(c^{-1}\) belong to \(\bigcap_{\height\mathfrak q=1}R_{\mathfrak q}=R\). Hence \(c\) is a regular function on the compactification. Since the compactification is an integral projective variety, \(c\) is constant.
\end{proof}

\begin{lemma}\label{lem:parabolic-character}
	We set \(G_{36}=V(U^3-V^3)\).
	There is a character \(\chi_{36}\colon \Gamma_s\to\mu_3\) such that \(G_{36}|_{36}g=\chi_{36}(g)G_{36}\) for every \(g\in \Gamma_s\).
	In particular, \(G_{108}=G_{36}^3\) is invariant under \(\Gamma_s\) in weight \(108\).
\end{lemma}
\begin{proof}
	We compute with \(G_{36}\) rather than with \(G_{108}=G_{36}^3\). If \(G_{36}|_{36}g=\chi_{36}(g)G_{36}\) for \(g\in\Gamma_s\), then \(G_{108}|_{108}g=\chi_{36}(g)^3G_{108}\).
	By Theorem~\ref{th:main}, the \(j\)-invariant \(j_E=j(E)\) of the base is a rational function on \(\AAp\).
	By Lemma~\ref{lem:marked-ratio}, the pullback of \(j_E\) to the period domain agrees with \(F/G_{108}\) on a dense open subset. Hence they agree as meromorphic functions on the period domain.

	Let \(g\) be an element of \(\Gamma_s\). Since \(gG_s(\mathfrak p)g^{-1}\subseteq G_s(\mathfrak p)\), the pairs \((F,G_{108})\) and \((F,G_{108})|_{108}g\) of forms of weight \(108\) are invariant under \(G_s(\mathfrak p)\). For a pair \((\phi_1,\phi_2)\) of forms invariant under \(G_s(\mathfrak p)\), let \(Z(\phi_1,\phi_2)\) be the common zero set of \(\phi_1\) and \(\phi_2\) in the Baily--Borel compactification of \(G_s(\mathfrak p)\backslash I_{2,2}\). The element \(g\) induces an automorphism of this compactification with \(Z((F,G_{108})|_{108}g)=g^{-1}Z(F,G_{108})\). Hence the common zero set of each pair has codimension at least two by Lemma~\ref{lem:marked-ratio}. The two pairs represent the same rational map to \(\PP^1\) since the pullback of \(j_E\) to the period domain is invariant under \(\Gamma_s\). By Lemma~\ref{lem:proportional}, the two pairs differ by a constant factor. Thus the line spanned by \(G_{108}\) is invariant under \(\Gamma_s\). Since \(G_{36}^3=G_{108}\), the cube of \((G_{36}|_{36}g)/G_{36}\) is constant. Since meromorphic functions on the period domain form a field, the ratio itself is a constant \(\chi_{36}(g)\). The relation \(G_{36}|_{36}(gg')=(G_{36}|_{36}g)|_{36}g'\) gives \(\chi_{36}(gg')=\chi_{36}(g)\chi_{36}(g')\) for \(g,g'\in \Gamma_s\). Since \(G_s(\mathfrak p)\) fixes \(G_{36}\) in weight \(36\), and since \(-I_4\) fixes the argument \(W\) and satisfies \(\det(-I_2)/\det(-I_4)=1\), the resulting character of \(\Gamma_s\) factors through the stabilizer \(S_\ell\) of \(\ell\) in \(\mathrm{PSp}_4(\FF_3)\).

	To show that every character of \(S_\ell\) has cube one, we choose a line \(\ell'\) that pairs nontrivially with \(\ell\), and we decompose the space into \(\ell\), the symplectic plane orthogonal to \(\ell+\ell'\) and \(\ell'\). If a representative of an element of \(S_\ell\) acts on \(\ell\) by \(a\in\FF_3^*=\{\pm1\}\), the product of the given representative with \(a^{-1}I\) is the unique representative acting trivially on \(\ell\). The action of this representative on \(\ell^\perp/\ell\) gives the split exact sequence
	\[
		1\longrightarrow N_\ell\longrightarrow S_\ell
		\longrightarrow\mathrm{SL}_2(\FF_3)\longrightarrow1
	\]
	with the section \(A\mapsto[\diag(1,A,1)]\). In the blocks of sizes \((1,2,1)\) given by \(\ell\), this plane and \(\ell'\), an element \(n\in N_\ell\) is block upper triangular with identity diagonal blocks. Thus we have \((n-I)^3=0\), and in characteristic three this gives \(n^3=I\). The elementary upper and lower unipotent matrices generate \(\mathrm{SL}_2(\FF_3)\) and have cube \(I\). Thus \(S_\ell\) is generated by elements of order three, and its characters take values in \(\mu_3\). Since \(\chi_{36}\) factors through \(S_\ell\), we obtain \(\chi_{36}^3=1\). Thus we have \(G_{108}|_{108}g=\chi_{36}(g)^3G_{108}=G_{108}\) for \(g\in \Gamma_s\).
\end{proof}

\begin{lemma}\label{lem:involution}
	For the isometry \(w\) of Lemma~\ref{lem:group-generators}, we have \(G_{108}|_{108}w=G_{108}\).
\end{lemma}
\begin{proof}
	The isometry \(w\) fixes \(K=\Lambda^\#/\Lambda\) pointwise, where \(\Lambda^\#\) is the dual lattice of \(\Lambda\) with respect to \(H\). The first two diagonal entries of \(H\) are units. The last block has zero diagonal and off-diagonal entries \(h(e_3,e_4)=1-\omega\) and \(h(e_4,e_3)=1-\bar\omega\), which are associates of \(\delta\). Hence we have
	\[
		\Lambda^\#=\Lambda+\ZZ[\omega]\mathbf E_2/\delta+\ZZ[\omega]\mathbf F_2/\delta.
	\]
	Since \(w\) fixes \(\mathbf E_2=e_3\) and \(\mathbf F_2=-\omega e_4\), it fixes the images of \(\mathbf E_2/\delta\) and \(\mathbf F_2/\delta\), which generate \(K\).
	Since \(w\) commutes with \(\rho\) and preserves \(H\), it induces an isomorphism, again denoted by \(w\), from the triple \((P,\lambda,\rho)\) at the period \(W\) to that at the period \(wW\). By the uniqueness in Lemma~\ref{lem:theta-basis}, the pullback under \(w\) of \(\Xi\) at \(wW\) is \(\Xi\) at \(W\).
	Since \(w\) fixes \(K\) pointwise and commutes with inversion, this pullback sends the symmetric lifts \(\Psi_{wW}\) and \(\Upsilon_{wW}\) of Lemma~\ref{lem:theta-basis} at \(wW\) to the symmetric lifts \(\Psi_W\) and \(\Upsilon_W\) at \(W\), by the uniqueness of symmetric lifts.
	Hence the uniqueness of the basis in Lemma~\ref{lem:theta-basis} gives \(w^*s_j(\,\cdot\,;wW)\in\CC^*s_j(\,\cdot\,;W)\) for \(j=0,1,-1\), with a factor independent of \(j\). We set \(\mathbf s(\,\cdot\,;W)=[s_0:s_1:s_{-1}]\) at the period \(W\), wherever \(s_0,s_1,s_{-1}\) do not all vanish. Then we have \(\mathbf s(\,\cdot\,;wW)=\mathbf s(\,\cdot\,;W)\circ w^{-1}\).

	To determine the image under \(w\) of the line \(V_1\) used for \(U/V\), we take the representatives of \(d_{11}\) and \(d_{12}\) given by \eqref{eq:three-rows} in the coordinates with respect to \(e_1\) and \(e_2\):
	\[
		d_{11}=v/\delta+(1+\omega,1),\qquad
		d_{12}=(1-\omega)(1,-1)/3=u/\delta+(0,-1).
	\]
	The first is the representative of \(d_{11}\) in the proof of Lemma~\ref{lem:rows}. The vectors \((1+\omega,1)\) and \((0,-1)\) lie in \(\Lambda\). Since \(w\) preserves \(\Lambda\) and exchanges \(u\) and \(v\), we have \(w(d_{11})\equiv d_{12}\pmod\Lambda\). Since \(w^{-1}=w\) and \(w(0)=0\), we obtain
	\[
		(V_0,V_1,V_2)(wW)=(V_0,V_2,V_1)(W).
	\]
	By Lemma~\ref{lem:theta-pullback}, the points \(V_1(W)\) and \(V_2(W)\) define lines in the plane of one cubic curve, namely the image of the base curve at \(W\) under the embedding by \(|3[0]|\). On the dense open subset of Proposition~\ref{prop:inverse}, \eqref{eq:chord} and \eqref{eq:hesse-inverse} give the parameter of this cubic from either line. Let \(k(V_0,V_j)\) be the right-hand side of \eqref{eq:hesse-inverse} computed from \(V_0\) and \(V_j\). Then we have
	\[
		k(V_0,V_1)(wW)=k(V_0,V_2)(W)=k(V_0,V_1)(W).
	\]
	Hence \(k=U/V\) is invariant under \(w\) as a rational function. Let \(G'\) be the intersection \(G_s(\mathfrak p)\cap w^{-1}G_s(\mathfrak p)w\). Since \(\delta w\) is integral in the basis \((\mathbf E_1,\mathbf E_2,\mathbf F_1,\mathbf F_2)\) and \(w(I+\delta^3B)w^{-1}=I+\delta(\delta w)B(\delta w)\), the group \(G'\) contains \(G_s(\mathfrak p^3)\). Since conjugation by \(w\) interchanges \(G_s(\mathfrak p)\) and \(w^{-1}G_s(\mathfrak p)w\), the group \(G'\) has finite index in both groups. The maps \([W]\mapsto[W]\) and \([W]\mapsto[wW]\) from \(G'\backslash I_{2,2}\) to \(G_s(\mathfrak p)\backslash I_{2,2}\) extend to finite morphisms of their Baily--Borel compactifications. The common zero sets of \((U,V)\) and \((U,V)|_9w\) are the inverse images of \(\{U=V=0\}\) under these two morphisms, respectively. Thus the two zero sets have codimension at least two by Lemma~\ref{lem:marked-ratio} and the dimension argument in its proof. Since \(w^2=1\) and \(G_{108}\) is a binary form of degree twelve in \(U\) and \(V\), Lemma~\ref{lem:proportional}, applied to \(G'\), gives
	\[
		(U,V)|_9w=\pm(U,V),\qquad G_{108}|_{108}w=G_{108} .
	\]
\end{proof}

\begin{lemma}\label{lem:character}
	The form \(G_{108}\) has trivial character on \(\Gamma\).
\end{lemma}
\begin{proof}
	Since \(\Gamma_s\) and \(w\) generate \(\Gamma\) by Lemma~\ref{lem:group-generators}, Lemmas~\ref{lem:parabolic-character} and~\ref{lem:involution} give \(G_{108}|_{108}g=G_{108}\) for every \(g\in\Gamma\). Hence \(F=j_EG_{108}\) satisfies \(F|_{108}g=(j_E\circ g)(G_{108}|_{108}g)=F\) for \(g\in\Gamma\).
	We show that \(F\) and \(G_{108}\) extend holomorphically across the boundary, as needed for Theorem~\ref{th:equation} and Lemma~\ref{lem:polar-support}. Let \(\varphi\) be the finite map of Baily--Borel compactifications induced by \(G_s(\mathfrak p)\subset\Gamma\). We choose \(m>0\) so that weight \(108m\) gives a line bundle on \(\AAp^*\) \cite[\S10.10 and Thm.~10.11, pp.~522--523]{BB}.
	Since \(\varphi^*F\) and \(\varphi^*G_{108}\) are polynomials in the five Hermitian theta constants, which are holomorphic, for each prime divisor \(D\) of \(\AAp^*\) and each prime divisor \(D'\) over \(D\), we have
	\[
		e(D'/D)\ord_D(F^m)=\ord_{D'}(\varphi^*F^m)\ge0,\qquad e(D'/D)\ord_D(G_{108}^m)=\ord_{D'}(\varphi^*G_{108}^m)\ge0
	\]
	in local frames. The integer \(e(D'/D)\) is the ramification index of \(\varphi\) along \(D'\). Hence \(F^m\) and \(G_{108}^m\) extend across the boundary of the normal variety \(\AAp^*\) \cite[Prop.~B.70(3)(a), p.~563]{GW}.
	For a function \(g_0\) representing \(F\) or \(G_{108}\) in a local frame near a boundary point on a smooth level cover, the extension of \(g_0^m\) gives a local bound on \(|g_0|=|g_0^m|^{1/m}\). Hence \(g_0\) extends holomorphically by the Riemann extension theorem.
\end{proof}

\begin{lemma}\label{lem:polar-support}
	On \(\AAp^*\), the zero set of \(G_{108}\) is \(\overline D_9\).
\end{lemma}
\begin{proof}
	Let \(D'\) be a prime divisor over a prime divisor \(D\) of \(\AAp^*\) as in the proof of Lemma~\ref{lem:character}. The orders of \(\varphi^*F\) and \(\varphi^*G_{108}\) along \(D'\) are not both positive, since \(\varphi^*F\) and \(\varphi^*G_{108}\) have no common zero of codimension one by Lemma~\ref{lem:marked-ratio}.
	Since \(m\ord_Dj_E=\ord_D(F^m)-\ord_D(G_{108}^m)\), the equalities for \(F^m\) and \(G_{108}^m\) in the proof of Lemma~\ref{lem:character} give, at every prime divisor \(D\),
	\[
		\ord_D(G_{108}^m)=m\max(0,-\ord_D j_E).
	\]
	Since \(G_{108}^m\) is a regular section of a line bundle on the normal projective variety \(\AAp^*\), its zero set is the support of its divisor. Hence the zero set of \(G_{108}\) is the support of the polar divisor of \(j_E\).

	The map from \(\HH\) to \(Y(1)\) sending a cover to its base elliptic curve is algebraic, and its composite with \(j\) is \(j_E\). Hence the poles of \(j_E\) lie in \(\AAp^*-\PPm(\HH)\), which is \(\overline D_9\) by Theorem~\ref{th:main}. Since \(\overline D_9\) is irreducible, we have only to show that \(\ord_{D_9}j_E<0\).
	By Proposition~\ref{prop:extended-prym-map}, we have the finite morphism \(\overline{\HH}\to\overline M_{1,4}/Q\) sending a cover to the \(Q\)-orbit of its base curve. We obtain four morphisms from \(\overline M_{1,4}\) to the coarse space \(\overline M_{1,1}\) by forgetting all markings but one and stabilizing.
	On the dense locus of smooth curves, translations identify the four one-pointed curves, and hence the four morphisms agree, since \(\overline M_{1,1}\) is separated. The common morphism is invariant under \(Q\) and factors through \(\overline M_{1,4}/Q\).
	The composite \(c\colon\overline{\HH}\to\overline M_{1,1}\) of the morphisms \(\overline{\HH}\to\overline M_{1,4}/Q\) and \(\overline M_{1,4}/Q\to\overline M_{1,1}\) extends the map sending a cover to its base curve. The morphism \(c\) sends the stratum \(B_{\rm ram}\) of Section~\ref{sec:locus} to the cusp, since the base of each cover in \(B_{\rm ram}\) is irreducible with one node.
	By Lemma~\ref{lem:ramified-node}, \(B_{\rm ram}\) is irreducible. Let \(\eta\) be the generic point of its closure in \(\overline{\HH}\), and let \(\mathfrak m\) be the maximal ideal of \(\OO_{\overline{\HH},\eta}\). By Proposition~\ref{prop:boundary}, \(\overline{\PPm}\) maps \(\eta\) to the generic point of \(\overline D_9\).
	Since \(j(q)=q^{-1}+744+O(q)\), the function \(1/j\) vanishes at the cusp, and \(\overline{\PPm}^*(1/j_E)=c^*(1/j)\) lies in \(\mathfrak m\). If \(\ord_{D_9}j_E\ge0\), then \(\overline{\PPm}^*j_E\) lies in \(\OO_{\overline{\HH},\eta}\), and \(1=\overline{\PPm}^*j_E\cdot\overline{\PPm}^*(1/j_E)\) lies in \(\mathfrak m\), which is a contradiction.
	Hence the polar divisor of \(j_E\) has support \(\overline D_9\), which yields the claim.
\end{proof}

\begin{theorem}\label{th:equation-body}
	Let \(U\) and \(V\) be the homogeneous polynomials of degree nine in the five Hermitian theta constants of Section~\ref{sec:five} given by \eqref{eq:UV}. We set \(G_{108}=V^3(U^3-V^3)^3\). With weights as in Section~\ref{sec:five}, \(G_{108}\) is a modular form of weight \(108\) and trivial character with respect to the unitary group \(\Gamma=\mathrm U(H,\ZZ[\omega])\), where \(H\) is the Hermitian form of the integral lattice of Section~\ref{sec:spaces}. As a rational function, the \(j\)-invariant of \(E\) is
	\[
		j(E)=\frac{27U^3(U^3+8V^3)^3}{G_{108}} .
	\]
	The zero divisor of \(G_{108}\) in \(\AAp\) has support \(D_9\), and \(\HH\) is the open subset \(D_+(G_{108})\) of \(\AAp^*\) on which \(G_{108}\) is nonzero.
\end{theorem}
\begin{proof}
	Lemma~\ref{lem:marked-ratio} gives the formula for \(j(E)\), and Lemma~\ref{lem:character} gives the claimed weight and character.
	By Lemma~\ref{lem:polar-support} and Theorem~\ref{th:main}, we have \(D_+(G_{108})=\AAp^*-\overline D_9=\HH\).
\end{proof}
In particular, for the graded ring \(R_\Gamma\) of forms with trivial character, with weights as in this section, the equality \(\AAp^*=\Proj R_\Gamma\) \cite[\S10.10 and Thm.~10.11, pp.~522--523]{BB} gives \(D_+(G_{108})=\Spec(R_\Gamma[G_{108}^{-1}])_0\). Hence we have \(\CC[\HH]=(R_\Gamma[G_{108}^{-1}])_0\).

\section{A Thomae-Type Period Formula}\label{sec:smooth-periods}

In this section, we prove Theorem~\ref{th:period-formula}.

\subsection{Elliptic theta functions and periods}\label{sec:smooth-elliptic}
In this subsection, we fix a family of covers with its marking and four holomorphic differentials on the covers, and we define their period matrix and its determinant.
For \(\tau_E\) in \(\mathfrak S_1\), we set \(\Lambda_E=\ZZ\tau_E+\ZZ\) and \(E=\CC/\Lambda_E\). We define a configuration space by
\[
	\mathcal U_{\rm sm}=\bigl\{(\tau_E,a,p_1,q_1)\in\mathfrak S_1\times\CC^3:
	p_1,\ 3a-p_1,\ q_1\text{ and }-q_1\text{ are distinct modulo }\Lambda_E\bigr\}.
\]
We choose the base point with \(\tau_E=64\sqrt{-1}\) as follows.
We first take the ordered lifts \((p_1,q_1,p_2,q_2)=(1/8,1/2,1/2+1/64,7/8)\) of the four branch points.
We translate by \(-(q_1+q_2)/2\) and set \(a=(p_1+p_2)/3\) in the translated coordinates.
Let \(\widetilde{\mathcal U_{\rm sm}}\) be the universal cover of the component containing this point. The family over \(\widetilde{\mathcal U_{\rm sm}}\) consists of the normalizations of the cyclic covers with
\[
	q_1+q_2=0,\qquad p_1+p_2=3a,\qquad L=\OO_E([0]+[a]).
\]
The equality \(L=\OO_E([0]+[a])\) selects \(a\bmod\Lambda_E\) among the nine solutions of \(3a=p_1+p_2\) on \(E\). We transport the cycles of Section~\ref{sec:marking} along paths in \(\widetilde{\mathcal U_{\rm sm}}\). For row vectors \(\alpha\) and \(\beta\) in \(\mathbb Q^g\) with \(g\ge1\), we set \(m=[\alpha,\beta]\) and
\[
	\vartheta[m](z,\Omega)=\sum_{n\in\ZZ^g+\alpha}
	\exp\bigl(\pi\sqrt{-1} n\Omega\Transpose n+2\pi\sqrt{-1} n\Transpose{(z+\beta)}\bigr),
	\qquad \Omega\in\mathfrak S_g,\quad z\in\CC^{1\times g}.
\]
As an extension of the notation of Section~\ref{sec:inverse}, the function \(\vartheta[m]\) is also denoted by \(\vartheta_{[\alpha,\beta]}\) in every genus, and by \(\vartheta[0]\) if \(m=[0,0]\). In genus one, for \(j\) and \(k\) in \(\{0,1\}\), the function with the characteristic \([j/2,k/2]\) is denoted by \(\vartheta_{jk}\). Primes on \(\vartheta_{11}\) denote derivatives with respect to the first argument. For \(c\in\CC\), we define functions \(P_c\), \(J_c\), \(Q\) and \(Y_C\) by
\begin{align*}
	P_c(z) & =\vartheta_{11}(z,\tau_E)\vartheta_{11}(z-c,\tau_E),                                                      \\
	J_c(z) & =\vartheta_{11}(z,\tau_E)\vartheta_{11}'(z-c,\tau_E)-\vartheta_{11}'(z,\tau_E)\vartheta_{11}(z-c,\tau_E), \\
	Q(z)   & =\vartheta_{11}(z-q_1,\tau_E)\vartheta_{11}(z-q_2,\tau_E),                                                \\
	Y_C^3  & =\vartheta_{11}(z-p_1,\tau_E)\vartheta_{11}(z-p_2,\tau_E)Q(z)^2 .
\end{align*}
To obtain the multipliers of \(Y_C\) exactly, and not only up to a cube root of unity, we continue \(Y_C\) along the horizontal and vertical loops of Section~\ref{sec:marking}, with \(\sigma^*Y_C=\omega Y_C\). At the chosen base point with \(\tau_E=64\sqrt{-1}\), we choose a real starting point \(x_0\) so that \(-1<x_0-z_0<0\) for each of the four lifts \(z_0\), and we take the vertical path from \(x_0\) to \(x_0+\tau_E\). Since \(q_2<x_0+1<p_1+1\), the translate of this path by \(1\) lies on the line \(\Re x=s_*\) for the choice \(s_*=x_0+1\) in Section~\ref{sec:marking}. Hence this path is a lift of the vertical loop. For a real number \(d\) with \(-1<d<0\), the multiplier of \(\vartheta_{11}\) under \(z\mapsto z+\tau_E\) gives the increment of \(\log\vartheta_{11}\) along the vertical path from \(d\) to \(d+\tau_E\) modulo \(2\pi\sqrt{-1}\). Since \(\vartheta_{11}(z,\tau_E)\) is positive on the vertical path from \(-1/2\) to \(-1/2+\tau_E\), the increment at \(d=-1/2\) is real. Hence this increment has no ambiguity modulo \(2\pi\sqrt{-1}\). By continuity in \(d\) on the interval \(-1<d<0\), we have
\[
	\int_d^{d+\tau_E}\frac{\vartheta_{11}'(z,\tau_E)}{\vartheta_{11}(z,\tau_E)}\,dz
	=-\pi\sqrt{-1}\tau_E-2\pi\sqrt{-1} d-\pi\sqrt{-1} .
\]
By summing these integrals at the points \(x_0-z_0\) for the four lifts \(z_0\), weighted by the exponents \(m_{p_1}=m_{p_2}=1\) and \(m_{q_1}=m_{q_2}=2\) in \(Y_C^3\), and dividing by three, we obtain
\begin{align*}
	\frac{Y_C(x_0+\tau_E)}{Y_C(x_0)}
	&=\exp\biggl(-2\pi\sqrt{-1}\tau_E-4\pi\sqrt{-1} x_0
	+\frac{2\pi\sqrt{-1}}{3}\sum_{z_0} m_{z_0}z_0-2\pi\sqrt{-1}\biggr)\\
	&=e^{-2\pi\sqrt{-1}\tau_E-4\pi\sqrt{-1} x_0+2\pi\sqrt{-1} a}.
\end{align*}
At the base point, we take the horizontal segment from \(z\) to \(z+1\) at height \(\Im z=t_*\), above the four real lifts \(p_1\), \(p_2\), \(q_1\) and \(q_2\). Along this path, by continuity in the real shift \(z_0\), the change in the logarithm of each factor is the same odd multiple of \(\pi\sqrt{-1}\). Thus we have \(Y_C(z+1)/Y_C(z)=1\). These choices are transported with the marking. We define the row \(\boldsymbol\eta=(\eta_1,\ldots,\eta_4)\) of differentials by
\[
	\boldsymbol\eta=\left(P_a/Y_C,\ J_a/(\vartheta_{11}(a,\tau_E)Y_C),\
	QP_{2a}/Y_C^2,\ QJ_{2a}/(\vartheta_{11}(2a,\tau_E)Y_C^2)\right)dz .
\]
For \(c\in\{a,2a\}\) with \(c\notin\Lambda_E\), the quotient \(J_c/P_c\) is the logarithmic derivative of \(\vartheta_{11}(z-c,\tau_E)/\vartheta_{11}(z,\tau_E)\). This logarithmic derivative has simple poles at \(0\) and \(c\). Thus, by the Riemann--Roch theorem, \(P_c\) and \(J_c\) represent a basis of \(H^0(E,\OO_E([0]+[c]))\). At a ramification point over \(z_0\in\{p_1,p_2,q_1,q_2\}\), we choose a local parameter \(w\) with \(z-z_0=w^3\). The orders of \(dz/Y_C\) and \(Q\,dz/Y_C^2\) at this point are \(1\) and \(0\), respectively, if \(z_0\) has exponent one, and \(0\) and \(1\), respectively, if \(z_0\) has exponent two. The functions \(P_c\), \(J_c\), \(Y_C\) and \(Q\) are periodic under \(z\mapsto z+1\). Under \(z\mapsto z+\tau_E\), the multipliers of \((P_c,J_c)\), \(Y_C\) and \(Q\) are \(u_c(z)\), \(u_a(z)\) and \(u_0(z)\), respectively, where
\[
	u_c(z)=e^{-2\pi\sqrt{-1}\tau_E-4\pi\sqrt{-1}z+2\pi\sqrt{-1}c}.
\]
Since \(u_{2a}u_0=u_a^2\), the multipliers cancel in each of the four differentials, which therefore descend to holomorphic differentials on \(C\). Thus \(\{\eta_1,\eta_2\}\) and \(\{\eta_3,\eta_4\}\) are bases of the \(\bar\omega\)- and \(\omega\)-eigenspaces of \(\sigma^*\) on \(H^0(C,\omega_C)\), respectively. To keep a basis when \(c\in\Lambda_E\), we extend the columns as follows. As \(c\) approaches \(0\), the quotient \(J_c/\vartheta_{11}(c,\tau_E)\) tends to
\[
	(\vartheta_{11}'(z,\tau_E)^2-\vartheta_{11}(z,\tau_E)\vartheta_{11}''(z,\tau_E))/\vartheta_{11}'(0,\tau_E),
\]
whose value at \(z=0\) is \(\vartheta_{11}'(0,\tau_E)\ne0\). Since \(P_0(0)=0\), this limit is not a multiple of \(P_0\). More generally, for integers \(l\) and \(m\), we set \(c=l+m\tau_E+\epsilon\) with \(\epsilon\to0\). Then the quasiperiodicity of \(\vartheta_{11}\) at \(z-c\) gives
\begin{equation}\label{eq:smooth-quasiperiod}
	J_c(z)=(-1)^{l+m}e^{-\pi\sqrt{-1} m^2\tau_E+2\pi\sqrt{-1}m(z-\epsilon)}
	\bigl(J_\epsilon(z)+2\pi\sqrt{-1}mP_\epsilon(z)\bigr).
\end{equation}
We subtract \(2\pi\sqrt{-1}m P_c(z)\) from \(J_c(z)\) before dividing by \(\vartheta_{11}(c,\tau_E)\), and we use the limit of \((J_c-2\pi\sqrt{-1}mP_c)/\vartheta_{11}(c,\tau_E)\) in the corresponding column at \(c=l+m\tau_E\). On a punctured disk centered at \(l+m\tau_E\) in the variable \(c\), this operation preserves \(\eta_1\wedge\cdots\wedge\eta_4\). Hence the resulting determinant is the holomorphic extension of \(\det P_{B,0}\) with \(P_{B,0}\) as in \eqref{eq:smooth-period-block}, including the case where both pairs of columns require this operation. The substitution \(Y_C\mapsto\omega Y_C\) multiplies this exterior product by \(\omega^{-6}=1\).

With \(r=\sigma_*^{-1}\) as in Section~\ref{sec:spaces}, the \(B\)-cycles of \(M_0=\Lambda+\ZZ[\omega]\mathbf E_2/\delta\) in the proof of Lemma~\ref{lem:rows} give the four integration cycles
\begin{equation}\label{eq:smooth-period-block}
	\begin{gathered}\mathbf a_1=\mathbf E_1/\delta=(1+r)e_1+re_2,\qquad \mathbf a_2=\mathbf E_2/\delta=e_3/\delta,\\
		P_{B,0}=\left(\int_{\gamma_j}\eta_k\right)_{j,k=1}^4,\quad
		\gamma=\Transpose{(\mathbf a_1,\mathbf a_2,r\mathbf a_1,r\mathbf a_2)}.\end{gathered}
\end{equation}
Thus \(P_{B,0}\) is the matrix \(B_0\) in the proof of Lemma~\ref{lem:rows} for \(\boldsymbol\eta\). The corresponding ordered \(A\)-cycles are \(\Transpose{(r\mathbf F_1,r\mathbf F_2,-\mathbf F_1,-\mathbf F_2)}\). In the marking of Section~\ref{sec:marking}, we set
\[
	(P_A)_{jk}=\int_{A_j}\eta_k,\qquad
	(B_\Lambda)_{jk}=\int_{B_j}\eta_k,\qquad
	\widehat B=\Delta^{-1}B_\Lambda,\qquad
	\tau_\theta=P_A\widehat B^{-1}.
\]
The rows of \(\widehat B\) are the periods over \(B_1\), \(B_2\), \(B_3\) and \(B_4/3\).

\begin{remark}\label{rem:period-block}
	We set \(B_\omega=(\int_{\mathbf a_l}\eta_k)_{l,k=1}^2\) and \(B_{\bar\omega}=(\int_{\mathbf a_l}\eta_{k+2})_{l,k=1}^2\).
	Since \(\sigma^*Y_C=\omega Y_C\), the factors \(Y_C^{-1}\) and \(Y_C^{-2}\) in \(\boldsymbol\eta\) give eigenvalues \(\omega\) and \(\bar\omega\), respectively, under \((\sigma^{-1})^*\).
	Hence the equality \(\int_{r\mathbf a_l}\eta_k=\int_{\mathbf a_l}(\sigma^{-1})^*\eta_k\) and \eqref{eq:smooth-period-block} give
	\[
		P_{B,0}=\begin{pmatrix}B_\omega&B_{\bar\omega}\\ \omega B_\omega&\bar\omega B_{\bar\omega}\end{pmatrix}.
	\]
	If we subtract \(\omega\) times each upper row from the corresponding lower row, we obtain
	\[
		\det P_{B,0}=(\bar\omega-\omega)^2\det B_\omega\det B_{\bar\omega}
		=-3\det B_\omega\det B_{\bar\omega}.
	\]
\end{remark}

\subsection{Comparison with the sections on the elliptic curve}\label{sec:smooth-a2}
We compare the series \(s_j\) of Section~\ref{sec:inverse} with sections on \(E\). In Lemma~\ref{lem:theta-pullback}, once the sections \(s_\nu\) and the section with divisor \(\Theta_T\) are fixed, the coordinates \(X_\nu\) are determined only up to a common nonzero scalar. If we multiply all \(X_\nu\) by such a scalar, the nonzero scalar factor in that lemma is divided by the same scalar. We now fix this common scalar by choosing the \(X_\nu\) as elliptic theta functions. We index the coordinates \(X_0,X_1,X_2\) of Lemma~\ref{lem:hesse-embedding} modulo three and set
\[
	X_j(x)=\omega^{-j}\vartheta_{[1/2-j/3,\,1/2]}(3x,3\tau_E),\qquad j=0,1,-1.
\]
Let \(\mu\colon E\times P\to J\) be the isogeny \((x,d)\mapsto f^*x+d\) of Lemma~\ref{lem:theta-pullback}. We set \(e_{\rm inv}=(1+r+r^2)/3\) on \(H_1(C,\mathbb Q)\). For the cycles \(\gamma^{\rm hor}_0\) and \(\gamma^{\rm vert}_0\) of Section~\ref{sec:marking}, we have
\[
	\begin{aligned}
		(1-e_{\rm inv})\gamma^{\rm hor}_0&=(2\gamma^{\rm hor}_0-\gamma^{\rm hor}_1-\gamma^{\rm hor}_2)/3\equiv B_4/3 \pmod{\Lambda},\\
		(1-e_{\rm inv})\gamma^{\rm vert}_0&=(2\gamma^{\rm vert}_0-\gamma^{\rm vert}_1-\gamma^{\rm vert}_2)/3=-A_4/3 .
	\end{aligned}
\]
Since \(e_{\rm inv}\gamma^{\rm hor}_0\) and \(e_{\rm inv}\gamma^{\rm vert}_0\) represent the images under \(f^*\) of the points \(1/3\) and \(\tau_E/3\) of \(E\), respectively, we obtain
\[
	\ker\mu=\langle(1/3,B_4/3),(\tau_E/3,-A_4/3)\rangle.
\]
Under translation by \((1/3,B_4/3)\), \(X_j\) and \(s_j\) acquire factors \(-\omega^{-j}\) and \(\omega^j\), respectively. For translation by \((\tau_E/3,-A_4/3)\), we complete the square in the series for \(X_j\) and for \(s_j\), with \((\tau_\theta)_{44}\) and \(z_4\) as in Section~\ref{sec:inverse}, and obtain
\[
	\begin{aligned}
		X_j(x+\tau_E/3)&=-e^{-\pi\sqrt{-1}\tau_E/3-2\pi\sqrt{-1}x}X_{j-1}(x),\\
		s_j\bigl(z-\tau_\theta\Transpose{(0,0,0,1/3)}\bigr)
		&=e^{-\pi\sqrt{-1}(\tau_\theta)_{44}/9+2\pi\sqrt{-1}z_4/3}s_{j-1}(z).
	\end{aligned}
\]
Since the factors in this display do not depend on \(j\), translations by \(\ker\mu\) preserve the line spanned by \(\sum_j X_js_j\).

We define matrices \(G_c\) and \(H_c\) of size five by the following display, where the entries of \(G_c\) not listed there are those of the identity matrix:
\[
	(G_c)_{11}=1/3,\quad (G_c)_{51}=1,\quad (G_c)_{55}=3,\qquad H_c=\diag(3,1,1,1,1).
\]
On the universal cover of \(E\times P\), the lift \(\Transpose{(1/3,0,0,0,1)}\) of \((1/3,B_4/3)\) gives the lattice of \(B\)-periods of \(J\)
\[
	\bigl(\ZZ\oplus\Delta\ZZ^4\bigr)+\ZZ\Transpose{(1/3,0,0,0,1)}=G_c\ZZ^5 .
\]
We set \(D_\tau=\diag(\tau_E,\tau_\theta)\). In these coordinates, for real columns \(\mathbf u\) and \(\mathbf v\) of size five, the polarization pairs \(D_\tau\mathbf u\) with \(\mathbf v\) by \(-\Transpose{\mathbf u}H_c\mathbf v\). Hence the columns of \(D_\tau H_c^{-1}\Transpose{(G_c^{-1})}\) pair with the columns of \(G_c\) by \(-I_5\). By this pairing and the other generator \((\tau_E/3,-A_4/3)\) of \(\ker\mu\), these columns are the \(A\)-cycles dual to the columns of \(G_c\). We normalize the period matrix so that the \(B\)-periods form the identity. This period matrix and the associated argument are
\[
	\Omega_C=G_c^{-1}D_\tau H_c^{-1}\Transpose{(G_c^{-1})},
	\qquad \zeta=G_c^{-1}\binom{x}{z},
\]
where \(z\) in this display is a column. We set
\[
	\begin{gathered}
		m'=(1,1,1,0,0)/2,\qquad m''=(1,1,1,0,-1)/2,\\
		m_*''=(4,1,1,0,-2)/2,\qquad m_*=[m',m_*''].
	\end{gathered}
\]
The characteristic \(m_*\) is even since \(4m'\Transpose{m_*''}=4+1+1=6\). For each of the three values of \(j\), the summation indices of \(X_j\) and \(s_j\) run over \(\ZZ+1/2-j/3\) and \(\ZZ^4+\Transpose{(1/2,1/2,0,j/3)}\), respectively.
For \(n=\Transpose{(n_1,\ldots,n_5)}\in\ZZ^5+\Transpose{m'}\), we take \(j\in\{0,1,-1\}\) with \(j\equiv n_5\bmod3\). Then the map \(n\mapsto(n_1-n_5/3,\Transpose{(n_2,n_3,n_4,n_5/3)})\) is a bijection from \(\ZZ^5+\Transpose{m'}\) onto the pairs of summation indices of \(X_j\) and \(s_j\) over the three values of \(j\).
Since \(\Transpose{(G_c^{-1})}n=\Transpose{(3n_1-n_5,n_2,n_3,n_4,n_5/3)}\) and \(m''n=(n_1+n_2+n_3-n_5)/2\), direct summation gives
\[
	\sum_j X_j(x)s_j(z)=\vartheta_{[m',m'']}(\Transpose\zeta,\Omega_C).
\]
As in Section~\ref{sec:inverse}, \(s_j(z)\) denotes the theta series with row argument \(\Transpose z\). Let \(\mathcal L_m\) be the symmetric line bundle on \(J\) for the characteristic \([m',m'']\).
This identity of theta series and Lemma~\ref{lem:theta-pullback} give
\[
	\mu^*\mathcal L_m\simeq\OO_E(3[0])\boxtimes\Xi\simeq\mu^*\OO_J(\Theta_T),
	\qquad
	\mathcal L_m\otimes\OO_J(-\Theta_T)\in\widehat J[2]\cap\ker(\mu^\vee)=\{0\},
\]
where the intersection is trivial because \(\ker\mu^\vee\) has order \(\deg\mu^\vee=9\), which is odd. Since the divisor of the section \(x\mapsto\sum_jX_j(x)s_j(0)\) contains \([0]\) by Lemma~\ref{lem:intersection} and \eqref{eq:axis}, we evaluate this section at \(x=1/2\) instead of \(x=0\). At \(x=1/2\) and \(z=0\), the translation of the argument \(\zeta\) by \(G_c^{-1}\Transpose{(1/2,0,0,0,0)}\) adds \((3,0,0,0,-1)/2\) to the lower characteristic. Hence we have
\[
	\sum_j X_j(1/2)s_j(0)=\vartheta[m_*](0,\Omega_C).
\]

Since \(q_1+q_2=0\) and \(L=\OO_E([0]+[a])\) in Section~\ref{sec:smooth-elliptic}, we have \(L(-D_2)\simeq\OO_E([a]-[0])\). Thus the point \(L(-D_2)\) of Section~\ref{sec:spaces} is the point \(a\) of Section~\ref{sec:smooth-elliptic}.
Hence Lemma~\ref{lem:intersection} and \eqref{eq:axis} show that \(0\notin \Bs(\Xi)\) and that the nonzero section \(x\mapsto\sum_j X_j(x)s_j(0)\) has divisor \([0]+[a]+[-a]\), counted with multiplicity. We set
\[
	\phi_a(x)=\vartheta_{11}(x,\tau_E)\vartheta_{11}(x+a,\tau_E)\vartheta_{11}(x-a,\tau_E).
\]
Since \(\vartheta_{11}(\cdot,\tau_E)\) has simple zeros exactly at the points of \(\Lambda_E\), the function \(\phi_a\) also has divisor \([0]+[a]+[-a]\) on \(E\). By a direct computation with the series and the characteristics in the definitions of \(\vartheta_{11}\) and \(X_j\), each function \(\psi\in\{\phi_a,X_0,X_1,X_{-1}\}\) satisfies
\[
	\psi(x+1)=-\psi(x),\qquad \psi(x+\tau_E)=-e^{-3\pi\sqrt{-1}\tau_E-6\pi\sqrt{-1}x}\psi(x).
\]
Hence the quotient \(\sum_j X_j(x)s_j(0)/\phi_a(x)\) is periodic with respect to \(\Lambda_E\) and has neither zeros nor poles. Since \(E\) is compact, this quotient is a constant \(c_*\in\CC^*\).
It remains to expand \(\phi_a\) in the basis \(X_0,X_1,X_{-1}\).
We set \(\mathbf1=(1,1,1)\) and \(\mathbf d=(0,1,-1)\). The arguments \(x\), \(x+a\) and \(x-a\) of the three factors of \(\phi_a\) form the vector \(x\mathbf1+a\mathbf d\). Let \(A_2=\mathbf1^\perp\cap\ZZ^3\) be the root lattice, and let \(A_2^\vee\) be its dual lattice in \(\mathbf1^\perp\) with respect to the dot product. In the basis \((1,-1,0),(0,1,-1)\), the Gram matrix of \(A_2\) has determinant \(3\), and hence \([A_2^\vee:A_2]=3\).
	The vector \(\varpi=(2,-1,-1)/3\) of \(\mathbf1^\perp\) has dot products \(1\) and \(0\) with the basis vectors \((1,-1,0)\) and \((0,1,-1)\), respectively, and hence it lies in \(A_2^\vee\) but not in \(A_2\). Thus the classes of \(0\), \(\varpi\) and \(-\varpi\) exhaust \(A_2^\vee/A_2\). For \(\beta_0\in A_2^\vee\) and \(z\in A_2\otimes_{\ZZ}\CC\), we define the theta series of the coset \(A_2+\beta_0\) by
\[
	\vartheta_{A_2+\beta_0}(z,\tau_E)=
	\sum_{\nu\in A_2+\beta_0}\exp\bigl(\pi\sqrt{-1}\tau_E(\nu,\nu)+2\pi\sqrt{-1}(\nu,z)\bigr),
\]
where the pairing is the complex bilinear extension of the dot product. This series is denoted by \(\vartheta_{A_2}\) if \(\beta_0=0\).

\begin{lemma}\label{lem:a2-coefficients}
	Let \(x\) be a complex number, and let \(z=(z_1,z_2,z_3)\) be an element of \(\CC^3\) with \(z_1+z_2+z_3=0\). Then we have
	\begin{equation}\label{eq:a2-product}
		\prod_{k=1}^3\vartheta_{11}(x+z_k,\tau_E)
		=-\sum_{j=0,\pm1}X_j(x)\vartheta_{A_2-j\varpi}(z,\tau_E).
	\end{equation}
	For \(z=a\mathbf d\), we have the following expansion of \(\phi_a\) in the basis \(X_0,X_1,X_{-1}\) of \(H^0(E,\OO_E(3[0]))\):
	\[
		\phi_a(x)=\sum_{j=0,\pm1} b^{A_2}_j(a)X_j(x),\qquad
		b^{A_2}_j(a)=-\vartheta_{A_2-j\varpi}(a\mathbf d,\tau_E),\qquad b^{A_2}_1(a)=b^{A_2}_{-1}(a).
	\]
\end{lemma}
\begin{proof}
	In the product of the three series at \(x\mathbf1+z\), the upper characteristics shift the integral index \(n\in\ZZ^3\) by \(\mathbf1/2\).
	For each \(n\), let \(l\in\ZZ\) and \(j\in\{0,1,-1\}\) be the integers with \((n,\mathbf1)=3l-j\). We set \(t=l+1/2-j/3\). We decompose \(n+\mathbf1/2\) orthogonally along \(\mathbf1\) and \(\mathbf1^\perp\) and obtain
	\[
		n+\mathbf1/2=t\mathbf1+\nu,\qquad
		\nu=n-(3l-j)\mathbf1/3.
	\]
	The vector \(\nu\) lies in \(A_2-j\varpi\), since \(\nu+j\varpi=n-l\mathbf1+j(1,0,0)\) has integral entries with sum zero. Conversely, for fixed \(l\) and \(j\), each element of \(A_2\) gives exactly one \(n\), namely its sum with \(l\mathbf1-j(1,0,0)\). Thus, for fixed \(l\) and \(j\), the vector \(\nu\) runs once over \(A_2-j\varpi\). Since \((\mathbf1,z)=(\mathbf1,\nu)=0\), the quadratic and linear terms in the argument of the exponential function split as
	\begin{align*}
		(t\mathbf1+\nu,t\mathbf1+\nu) & =3t^2+(\nu,\nu), \\
		(t\mathbf1+\nu,x\mathbf1+z)   & =3tx+(\nu,z).
	\end{align*}
	The three lower characteristics contribute \(e^{3\pi\sqrt{-1}t}\). The corresponding term of \(X_j\) has phase \(\omega^{-j}e^{\pi\sqrt{-1}t}\). The ratio of \(e^{3\pi\sqrt{-1}t}\) to this phase is
	\[
		\omega^je^{2\pi\sqrt{-1}t}=\omega^je^{2\pi\sqrt{-1}(l+1/2-j/3)}=-1.
	\]
	The product of the three series converges absolutely. We group its terms by \(j\) and obtain \eqref{eq:a2-product}.
	At \(z=a\mathbf d\), the left side is \(\phi_a(x)\), which gives the asserted coefficients. The isometry \(g(z_1,z_2,z_3)=(-z_1,-z_3,-z_2)\) fixes \(\mathbf d\) and sends \(\varpi\) to \(-\varpi\). The reindexing \(\nu\mapsto g\nu\) preserves both \((\nu,\nu)\) and \((\nu,a\mathbf d)=(g\nu,a\mathbf d)\). Hence we have \(b^{A_2}_1(a)=b^{A_2}_{-1}(a)\).
\end{proof}

\begin{remark}
	The later argument uses only \(b^{A_2}_0(a)=-\vartheta_{A_2}(a\mathbf d,\tau_E)\) from Lemma~\ref{lem:a2-coefficients}. Since \(X_j(x+l/3)=(-1)^l\omega^{-jl}X_j(x)\), the sum of the translates \(\phi_a(x+l/3)\) with coefficients \((-1)^l\) for \(l=0,1,2\) equals \(3b^{A_2}_0(a)X_0(x)\). Since \(\phi_a\) is odd and \(\phi_a(x+1)=-\phi_a(x)\), evaluation at \(x=1/6\) gives
	\[
		b^{A_2}_0(a)=\frac{2\phi_a(1/6)-\phi_a(1/2)}{3\vartheta_{11}(1/2,3\tau_E)},
	\]
	where \(\vartheta_{11}(1/2,3\tau_E)=X_0(1/6)\ne0\). Since \((-m-n,m,n)\) runs once over \(A_2\) for integers \(m\) and \(n\), the substitution \(m+n=2l+j\) and \(m-n=2k+j\) with \(j\in\{0,1\}\) gives
	\[
		b^{A_2}_0(a)=-\sum_{m,n\in\ZZ}e^{2\pi\sqrt{-1}\tau_E(m^2+mn+n^2)+2\pi\sqrt{-1}a(m-n)}
		=-\sum_{j=0}^1\vartheta_{j0}(0,6\tau_E)\vartheta_{j0}(2a,2\tau_E).
	\]
\end{remark}
\begin{corollary}\label{cor:theta-value-zero}
	We set \(m_*=[m',m_*'']\) with \(m'=(1,1,1,0,0)/2\) and \(m_*''=(4,1,1,0,-2)/2\). If \(\phi_a(1/2)\ne0\), then
	\[
		s_0(0)=\frac{b^{A_2}_0(a)\,\vartheta[m_*](0,\Omega_C)}
		{\phi_a(1/2)} .
	\]
\end{corollary}
\begin{proof}
	By Lemma~\ref{lem:a2-coefficients}, the coefficients of \(X_j\) on the two sides of \(\sum_j X_j(x)s_j(0)=c_*\phi_a(x)\) give \(s_j(0)=c_*b^{A_2}_j(a)\). Since the sum on the left is \(\vartheta[m_*](0,\Omega_C)\) at \(x=1/2\), we have \(\vartheta[m_*](0,\Omega_C)=c_*\phi_a(1/2)\), which determines \(c_*\) since \(\phi_a(1/2)\ne0\). The case \(j=0\) gives the formula.
\end{proof}

The following two propositions are not used in the proof of Theorem~\ref{th:period-formula}.
\begin{proposition}\label{prop:a2-kummer}
	For a fixed \(\tau_E\), we set \(A(v)=\vartheta_{A_2}(v\mathbf d,\tau_E)\) and \(B(v)=\vartheta_{A_2-\varpi}(v\mathbf d,\tau_E)\).
	Then \(\{v,-v\}\mapsto[A(v):B(v)]\) identifies \(E/\{\pm1\}\) with \(\PP^1\). Let \(W\in I_{2,2}\) represent the marked polarized Prym variety at a point of \(\widetilde{\mathcal U_{\rm sm}}\) over a point \((\tau_E,a,p_1,q_1)\) of \(\mathcal U_{\rm sm}\), and let \(X=\Theta_0(W)\) and \(Y=\Theta_{(0,1)}(W)\) be as in Lemma~\ref{lem:rows}. We identify \(E\) with \(E_k\) by \(x\mapsto[X_0(x):X_1(x):X_{-1}(x)]\), which sends \(0\) to \(O\) by Lemma~\ref{lem:hesse-embedding}. Then for \(V_0=(X:Y:Y)\),
	\[
		[X:Y]=[A(a):B(a)],\qquad
		\Div_v(YA(v)-XB(v))=[a]+[-a]=V_0\cdot E_k-[O].
	\]
	If \(2a=0\) on \(E\), the divisor is \(2[a]\).
\end{proposition}
\begin{proof}
	Let \(\psi\) be \(A\) or \(B\). For every summation index \(\nu\) of \(\psi\), the pairing \((\nu,\mathbf d)\) is an integer. By shifting the summation index by \(\mathbf d\) and using \((\mathbf d,\mathbf d)=2\), we obtain
	\[
		\psi(v+1)=\psi(v),\qquad \psi(v+\tau_E)=e^{-2\pi\sqrt{-1}\tau_E-4\pi\sqrt{-1}v}\psi(v).
	\]
	Since these are the multipliers of \(\vartheta_{11}(v,\tau_E)^2\), the functions \(A\) and \(B\) are sections of \(\OO_E(2[0])\). Since the negation \(\nu\mapsto-\nu\) of the summation index preserves \(A_2\), we have \(A(-v)=A(v)\). This negation takes \(A_2-\varpi\) to \(A_2+\varpi\). Thus Lemma~\ref{lem:a2-coefficients} gives \(B(-v)=-b^{A_2}_{-1}(v)=-b^{A_2}_1(v)=B(v)\). Since \(b^{A_2}_0(v)=-A(v)\) and \(b^{A_2}_1(v)=b^{A_2}_{-1}(v)=-B(v)\) by Lemma~\ref{lem:a2-coefficients} with \(a=v\), a common zero \(v\) of \(A\) and \(B\) would make \(\phi_v\) identically zero, but its three factors are nonzero for \(x\notin\{0,v,-v\}\) on \(E\).
	Since \(A\) and \(B\) have no common zero and a nonzero section of \(\OO_E(2[0])\) has zeros, \(A\) and \(B\) are not proportional. Hence \([A:B]\) is a morphism of degree two. Since \(A\) and \(B\) are even and the quotient map \(E\to E/\{\pm1\}\) has degree two, the map \(E/\{\pm1\}\to\PP^1\) induced by \([A:B]\) is an isomorphism of smooth projective curves.
	Since \(s_j(0)=c_*b^{A_2}_j(a)\) with \(c_*\ne0\) by the proof of Corollary~\ref{cor:theta-value-zero}, Lemma~\ref{lem:rows} gives
	\[
		\begin{aligned}
			[A(a):B(a):B(a)]&=[s_0(0):s_1(0):s_{-1}(0)]\\
			&=[\Theta_0(W):\Theta_{(0,1)}(W):\Theta_{(0,-1)}(W)]=[X:Y:Y].
		\end{aligned}
	\]
	Therefore, the divisor of \(YA-XB\) is the fiber of \([A:B]\) over \([X:Y]\). Since \(A\) and \(B\) are even and \([A(a):B(a)]=[X:Y]\), this fiber is \([a]+[-a]\), which equals \(2[a]\) if \(2a=0\). Since \(V_0=\ell(0)\) and the identification sends \(0\) to \(O\), \eqref{eq:axis} gives \(V_0\cdot E_k-[O]=[a]+[-a]\).
\end{proof}

\begin{proposition}
	On \(\widetilde{\mathcal U_{\rm sm}}\), we use the lifts \(p_1\), \(q_1\) and \(q_2\) of Section~\ref{sec:smooth-elliptic}. For \(l=1,2\), we set \(u_{1l}=(p_1-q_l)/3\) and \(z^{(l)}=(-u_{1l},a-u_{1l},2u_{1l}-a)\). Let \(R_1\) and \(S_l\) be the ramification points over \(p_1\) and \(q_l\), respectively. We set \(d_{1l}=[R_1-S_l]-f^*u_{1l}\), using the class of \(u_{1l}\) in \(E\). The lines \(V_1\) and \(V_2\) in \eqref{eq:three-rows} satisfy
	\[
		V_l=[s_j(d_{1l})]_{j=0,1,-1}
		=\big[\vartheta_{A_2-j\varpi}(z^{(l)},\tau_E)\big]_{j=0,1,-1}.
	\]
	Let \(W\in I_{2,2}\) represent the marked polarized Prym variety. Lemma~\ref{lem:rows} gives \(V_1=(x:y:z)\). For the chosen marking, the coordinates of \(V_2\) are given by
	\[
		V_2=\left[
		\sum_{\xi\in\ZZ[\omega]^2+(0,j)/\delta}
		\omega^{-(\xi_1\bmod\mathfrak p)}e^{2\pi\sqrt{-1}\xi^*W\xi}
		\right]_{j=0,1,-1}.
	\]
\end{proposition}
\begin{proof}
	We use the paths \(\mathcal I_l\) from \(S_l\) to \(R_1\) of Lemma~\ref{lem:three-rows-paths}, transported with the marking along paths in \(\widetilde{\mathcal U_{\rm sm}}\). We lift the image of \(\mathcal I_l\) under \(f\) to a path in \(\CC\) that starts at \(q_l\). This lift ends at a point of \(p_1+\Lambda_E\).
	This point minus \(p_1\) has the form \(\alpha+\beta\tau_E\) with integers \(\alpha\) and \(\beta\) that depend continuously on the point of \(\widetilde{\mathcal U_{\rm sm}}\). Hence they are constant, and they vanish at the base point by the choice of the lifts in Section~\ref{sec:smooth-elliptic}. Hence we have \(\int_{\mathcal I_l}f^*dz=p_1-q_l\) in \(\CC\), and \(u_{1l}\) is the point of Lemma~\ref{lem:three-rows-paths}.
	Therefore, Lemma~\ref{lem:three-rows-paths} gives \(V_l=\ell(d_{1l})=[s_j(d_{1l})]_{j=0,1,-1}\).

	Since the entries of \(z^{(l)}\) sum to zero, \eqref{eq:a2-product} applies. Thus the product on the left side of \eqref{eq:a2-product} at \(z=z^{(l)}\) has the same multipliers as \(X_j\), and its three factors give the divisor \([u_{1l}]+[u_{1l}-a]+[a-2u_{1l}]\). By evaluating at \(d_{1l}\) the pullback by \(\mu\) of a section with divisor \(\Theta_T\) as in Lemma~\ref{lem:theta-pullback}, we obtain the section \(\sum_j X_j(x)s_j(d_{1l})\) defining \(\ell(d_{1l})\). By Lemma~\ref{lem:intersection} and \eqref{eq:chord}, we have \(d_{1l}\notin \Bs(\Xi)\), and this section has the same divisor as the product, including multiplicities. As in the case of \(c_*\), the two sections are proportional, and comparison of their coefficients in the basis \(X_j\) of \(H^0(E,\OO_E(3[0]))\) gives the asserted coordinates of both lines.
	For \(l=1\), Lemma~\ref{lem:rows} gives \(V_1=(x:y:z)\). For \(l=2\), the proof of Lemma~\ref{lem:involution} gives the representative \((1-\omega)(1,-1)/3\) of \(d_{12}\), and this representative is also denoted by \(d_{12}\). In the coordinates with respect to \(e_1\) and \(e_2\), \eqref{eq:smooth-period-block} gives \(\mathbf a_1=(1+\omega,\omega)\), and we have
	\[
		d_{12}-\mathbf a_1/\delta=(0,-1)\in\Lambda.
	\]
	Since \(d_{12}\notin \Bs(\Xi)\) and the lattice multiplier \(a_{\mathbf l}\) in Section~\ref{sec:inverse} is common to all three sections, we can evaluate at \(\mathbf a_1/\delta\) the series \(t_j\) in the proof of Lemma~\ref{lem:rows}. The values of the series \(t_j\) at \(\mathbf a_1/\delta\) give the same point of \(\PP^2\) as the values of the \(s_j\) at \(d_{12}\).
	Since \(r\) acts as multiplication by \(\omega\) on \(\Lambda\) and \(1/\delta=-(1+2\omega)/3\), the row of coefficients of \(\mathbf a_1/\delta\) on the ordered \(B\)-cycles \((\mathbf a_1,\mathbf a_2,r\mathbf a_1,r\mathbf a_2)\) is \((-1,0,-2,0)/3\). For a row \(b\) of coefficients on the \(B\)-cycles, the row of periods of \(\boldsymbol\eta\) on the corresponding cycle is \(bB_0\), which gives the normalized argument \(\zeta_0=(bB_0)B_0^{-1}=b\) as in the proof of Lemma~\ref{lem:rows}. In the series \(t_j\), the shift \(j\varepsilon_2\) leaves the first components \(m_1\) and \(n_1\) of \(m\) and \(n\) integral. Translation of the argument by \((-1,0,-2,0)/3\) multiplies each term by \(\omega^{-m_1-2n_1}\). Since \(\xi_1=m_1-\bar\omega n_1\) and \(\bar\omega\equiv1\bmod\mathfrak p\), this factor is
	\[
		\omega^{-m_1-2n_1}=\omega^{-(\xi_1\bmod\mathfrak p)},
	\]
	which yields the sum for \(V_2\).
\end{proof}

\subsection{A theta constant on the Jacobian}
In this subsection, we give the eighth power of the theta constant \(\vartheta[m_*](0,\Omega_C)\), which equals \(c_*\phi_a(1/2)\).
Let \(\Pi_c\) be the matrix of \(B\)-periods of \((f^*dz/3,\boldsymbol\eta)\) on the Jacobian, with one cycle per row. Here, the \(B\)-cycles of \(J\) are given by the columns of \(G_c\) in the coordinates on the universal cover of \(E\times P\) in Section~\ref{sec:smooth-a2}. Along the inclusion \(f^*\colon E\to J\), the first differential pulls back to \(dz\) because \(\Nm_f f^*=[3]\). The four differentials of trace zero pull back to zero. On \(P\), the invariant differential \(f^*dz/3\) vanishes. Hence we have
\[
	\Pi_c=\Transpose{G_c}\diag(1,\widehat B),\qquad
	\det\Pi_c=\det\widehat B.
\]
The second equality follows from \(\det G_c=1\).
\begin{lemma}\label{lem:smooth-absolute}
	For the ordered differentials \((f^*dz/3,\boldsymbol\eta)\), their matrix \(\Pi_c\) of \(B\)-periods, and the characteristic \(m_*\) of Section~\ref{sec:smooth-a2}, on the locus of \(\widetilde{\mathcal U_{\rm sm}}\) where \(\vartheta_{11}(2a,\tau_E)\ne0\), we have
	\begin{equation}\label{eq:smooth-absolute}
		\frac{\vartheta[m_*](0,\Omega_C)^8}
		{\phi_a(1/2)^8}
		=\left(\frac{\vartheta_{11}(p_1-p_2,\tau_E)\vartheta_{11}(q_1-q_2,\tau_E)\det\Pi_c}{3(2\pi)^2}\right)^4 .
	\end{equation}
\end{lemma}
We prove the identity in Appendix~\ref{app:smooth-absolute}.

\subsection{Comparison of the eighth powers}
\begin{lemma}
	On the locus of \(\widetilde{\mathcal U_{\rm sm}}\) where \(\vartheta_{11}(2a,\tau_E)\ne0\) and \(\det P_{B,0}\,\vartheta_{A_2}(a\mathbf d,\tau_E)\ne0\), we have
	\begin{equation}\label{eq:smooth-eighth}
		\kappa_{\rm sm}:=\frac{3(2\pi)^2\Theta_0(W)^2}
		{\det P_{B,0}\,\vartheta_{11}(p_1-p_2,\tau_E)\,\vartheta_{11}(q_1-q_2,\tau_E)\,
			\vartheta_{A_2}(a\mathbf d,\tau_E)^2},\qquad
		\kappa_{\rm sm}^4=1.
	\end{equation}
\end{lemma}
\begin{proof}
	To apply the theta transformation law, we first show that the characteristic of \(s_0\) in the basis for \(\widehat B\) and the zero characteristic in the basis for \(P_{B,0}\) define the same quadratic refinement.
	Since translation by \(B_4/3\) fixes \(s_0\), the section \(s_0\) descends to a theta function for the lattice \(\Lambda+\ZZ B_4/3\) with a principal polarization. Since \(B_4/3=\omega^2\mathbf a_2\) lies in \(M_0\) by the proof of Lemma~\ref{lem:rows}, and \(\Lambda\) has index three in both lattices, this lattice is \(M_0\). Since the index \([M_0:\Lambda]=3\) is odd, the map \(\Lambda/2\Lambda\to M_0/2M_0\) is an isomorphism. On \(M_0/2M_0\), these two characteristics define quadratic refinements of the same bilinear form. Both are \(r\)-invariant by Section~\ref{sec:inverse} and the proof of Lemma~\ref{lem:rows}. Hence their difference \(\mathfrak d\) is an \(r\)-invariant linear form, and we have \(\mathfrak d\circ(1-r)=0\). Since \(1+r+r^2=0\), the identity \((1-r)(2+r)=3\) shows that \(1-r\) is invertible on \(M_0/2M_0\), and hence \(\mathfrak d=0\). In the basis for \(P_{B,0}\), the ordinary theta series with zero characteristic equals \(\Theta_0(W)\) term by term by the proof of Lemma~\ref{lem:rows}. Let \(M\) be the matrix of the change from the basis for \(\widehat B\) to the basis for \(P_{B,0}\) as in Section~\ref{sec:spaces}, and let \(C_M\) and \(D_M\) be its lower blocks. Then we have
	\[
		P_{B,0}=(C_M\tau_\theta+D_M)\widehat B,\qquad
		\Theta_0(W)^8=\det(C_M\tau_\theta+D_M)^4 s_0(0)^8
	\]
	by the theta transformation law in Appendix~\ref{app:smooth-absolute}, applied to these two characteristics. For half-integral characteristics, the remaining factors are an eighth root of unity and the branch of a square root, and both disappear in the eighth power. Hence we have
	\[
		\frac{\Theta_0(W)^8}{(\det P_{B,0})^4}=
		\frac{s_0(0)^8}{(\det\widehat B)^4}.
	\]
	Since \(\vartheta_{11}(\cdot,\tau_E)\) vanishes only on \(\Lambda_E\), since \(1/2\notin\Lambda_E\), and since \(1/2\pm a\in\Lambda_E\) would give \(2a\in\Lambda_E\), we have \(\phi_a(1/2)\ne0\) where \(\vartheta_{11}(2a,\tau_E)\ne0\). In the preceding equality, we substitute the value of \(s_0(0)\) in Corollary~\ref{cor:theta-value-zero} with \(b^{A_2}_0(a)=-\vartheta_{A_2}(a\mathbf d,\tau_E)\) from Lemma~\ref{lem:a2-coefficients}, and we apply \eqref{eq:smooth-absolute} to the quotient \(\vartheta[m_*](0,\Omega_C)^8/\phi_a(1/2)^8\). Since \(\det\Pi_c=\det\widehat B\), the determinant factors cancel, and we obtain \(\kappa_{\rm sm}^4=1\).
\end{proof}

\subsection{The square of the theta constant}
\begin{theorem}\label{th:period-formula-body}
	Let a smooth cover and its marking be given by a point of the universal cover \(\widetilde{\mathcal U_{\rm sm}}\) of the configuration space in Section~\ref{sec:smooth-elliptic}. We have \(E=\CC/(\ZZ\tau_E+\ZZ)\), and the complex numbers \(p_1\), \(p_2\), \(q_1\), \(q_2\) and \(a\) are as in Section~\ref{sec:smooth-elliptic}. The images of \(p_1\), \(p_2\), \(q_1\) and \(q_2\) in \(E\) are pairwise distinct. Let \(W\in I_{2,2}\) represent the marked polarized Prym variety. We set \(A_2=(1,1,1)^\perp\cap\ZZ^3\) and \(\mathbf d=(0,1,-1)\). With the period matrix \(P_{B,0}\) of \eqref{eq:smooth-period-block}, the odd Jacobi theta function \(\vartheta_{11}(\,\cdot\,,\tau_E)\) and the theta series \(\vartheta_{A_2}\) of Section~\ref{sec:smooth-a2}, the Hermitian theta constant \(\Theta_0\) of Section~\ref{sec:five} satisfies
	\begin{equation}\label{eq:smooth-square}
		\Theta_0(W)^2=-\frac{\det P_{B,0}}{3(2\pi)^2}\,
		\vartheta_{11}(p_1-p_2,\tau_E)\,\vartheta_{11}(q_1-q_2,\tau_E)\,
		\vartheta_{A_2}(a\mathbf d,\tau_E)^2.
	\end{equation}
	If \(a\) or \(2a\) belongs to the period lattice of \(E\), we use in \eqref{eq:smooth-square} the holomorphic extension of the determinant obtained by the column operations in Section~\ref{sec:smooth-elliptic}.
\end{theorem}
\begin{proof}
	By \eqref{eq:smooth-eighth}, \(\kappa_{\rm sm}\) is locally constant. In Appendix~\ref{app:smooth-phase}, we compute its limit along a path with \(\tau_E=\sqrt{-1}y,\ y\to+\infty\), with the cycles ordered as in \eqref{eq:smooth-period-block}. As we check there, the path starts at the base point of Section~\ref{sec:smooth-elliptic}, and \(\vartheta_{11}(2a,\tau_E)\ne0\) on it. Since the limit is \(-1\), we have \(\kappa_{\rm sm}=-1\) on an open neighborhood of a point on this path where the denominator is nonzero. By clearing the denominator there, we obtain \eqref{eq:smooth-square}.
	At the points where \(\vartheta_{11}(a,\tau_E)\vartheta_{11}(2a,\tau_E)=0\), we use the column operation of Section~\ref{sec:smooth-elliptic} with the limit of \((J_c-2\pi\sqrt{-1}mP_c)/\vartheta_{11}(c,\tau_E)\). As in Section~\ref{sec:smooth-elliptic}, the resulting determinant is the holomorphic extension of \(\det P_{B,0}\). Thus both sides of \eqref{eq:smooth-square} are holomorphic on the connected manifold \(\widetilde{\mathcal U_{\rm sm}}\). By the identity theorem, their equality on the open neighborhood where \(\kappa_{\rm sm}=-1\) implies their equality on \(\widetilde{\mathcal U_{\rm sm}}\).
\end{proof}

\appendix
\section{Absolute Normalization on the Jacobian}\label{app:smooth-absolute}
In this appendix, we prove Lemma~\ref{lem:smooth-absolute}.
\begin{proof}[Proof of Lemma~\ref{lem:smooth-absolute}]
	For fixed \(\tau_E\), we parametrize the lifts to \(\CC\) of the branch points and of \(a\) by complex numbers \(t\), \(u\) and \(v\) as follows:
	\[
		(p_1,p_2,q_1,q_2)=(3t+u,3t-u,v,-v),\qquad a=2t .
	\]
	We compute the eighth power of the theta constant of \(\OO_C(T)\otimes f^*\OO_E([1/2]-[0])\), with the characteristic \(m_*\) and the differentials \((f^*dz/3,\boldsymbol\eta)\) of Section~\ref{sec:smooth-periods}.
	We set
	\[
		\mathcal R=\frac{\vartheta[m_*](0,\Omega_C)^8}{(\det\Pi_c)^4}.
	\]
	Since \(p_1-p_2=2u\) and \(q_1-q_2=2v\), the identity \eqref{eq:smooth-absolute} takes the form
	\[
		\mathcal R=\vartheta_{11}(2u,\tau_E)^4\vartheta_{11}(2v,\tau_E)^4\phi_a(1/2)^8/[3^4(2\pi)^8].
	\]

	\par\smallskip\noindent\textit{The theta transformation law.}
	Let \(\gamma\) and \(\gamma'\) be symplectic bases, and let \(M=\left(\begin{smallmatrix}A_M&B_M\\ C_M&D_M\end{smallmatrix}\right)\) be the matrix with \(\gamma'=M\gamma\) as in Section~\ref{sec:spaces}.
	If a theta characteristic has rows \(m=[\alpha,\beta]\) in the basis \(\gamma\), its rows \(M[m]=[\alpha_M,\beta_M]\) in the basis \(\gamma'\) are given by \cite[\S21.5(ii), (21.5.9)]{DLMFtheta}
	\[
		\binom{\Transpose{\alpha_M}}{\Transpose{\beta_M}}
		\equiv\begin{pmatrix}D_M&-C_M\\-B_M&A_M\end{pmatrix}
		\binom{\Transpose\alpha}{\Transpose\beta}
		+\frac12\binom{\diag(C_M\Transpose{D_M})}
		{\diag(A_M\Transpose{B_M})}\pmod{\ZZ^{2g}},
	\]
	where \(\diag\) in this formula is the column of diagonal entries.
	If we change the representative of a half-integral characteristic modulo \(\ZZ^{2g}\), the theta constant is multiplied by \(\pm1\), and this sign disappears in the eighth power.
	Let \(\Omega\) be the period matrix in the basis \(\gamma\). For a half-integral characteristic \(m\), the eighth power of the theta constant with characteristic \(M[m]\) in the basis \(\gamma'\) is \(\det(C_M\Omega+D_M)^4\) times that with characteristic \(m\) in the basis \(\gamma\).
	This follows from the transformation formula of theta constants \cite[Ch.~V, \S1, Thm.~2, Cor., p.~176]{Igusa}. Its constant has eighth power one, and so does its phase for a half-integral characteristic \cite[Ch.~V, \S2, Thm.~3 and its proof, p.~182]{Igusa}.
	In the bases \(\gamma\) and \(\gamma'\), respectively, the characteristics \(m_*\) and \(M[m_*]\) represent the same line bundle \(\OO_C(T)\otimes f^*\OO_E([1/2]-[0])\).
	Thus, after we take eighth powers, the numerator of \(\mathcal R\) acquires the same factor \(\det(C_M\Omega_C+D_M)^4\) as its denominator.
	Hence \(\mathcal R\) is independent of the symplectic basis also when \(u\), \(v\) and \(t\) approach a collision of two branch points on \(E\).
	After each such change of basis, the transformed characteristic \(M[m_*]\) of the same line bundle is again denoted by \(m_*\).

	\par\smallskip\noindent\textit{Collisions of branch points.}
	Two types of collisions of branch points occur.
	At a collision of some \(p_k\) with some \(q_l\), which have different exponents, we show that \(\mathcal R\) is regular.
	At a collision \(p_1=p_2\) or \(q_1=q_2\), where \(2u\in\Lambda_E\) or \(2v\in\Lambda_E\), respectively, we show that \(\mathcal R\) has a zero of order at least four.
	In both cases, we fix general values of the other parameters and choose the coordinate \(z\) so that \(z=0\) at the collision.

	At a collision of two branch points with different exponents, the three branches of \(Y_C\) on the normalization are asymptotic to a common nonzero constant times \(\omega^jz\) for \(j=0,1,2\), and \(Q\) has a simple zero there.
	For \(c\in\{a,2a\}\), we replace the numerators by a holomorphic frame of \(H^0(E,\OO_E([0]+[c]))\) consisting of a section that is nonzero at the collision, which exists by global generation, and a section that vanishes there.
	This replacement multiplies \(\det\Pi_c\) by a holomorphic function without zeros.
	The two forms with nonvanishing numerators have vectors of residues at the three preimages of \(z=0\) proportional to \((1,\bar\omega,\omega)\) and \((1,\omega,\bar\omega)\), respectively.
	The other two forms belong to distinct nontrivial characters, and together with \(dz\) they give three linearly independent holomorphic forms on the normalization, which has genus three.
	As \(B\)-cycles, we take the \(B\)-cycles of a symplectic basis of the integral homology of the normalization and two circles about the first two preimages. The \(A\)-cycles dual to the circles run through the pair of pants that replaces the three preimages under smoothing.
	On the circles, the periods tend to \(2\pi\sqrt{-1}\) times the residues. Hence the first two entries of the two vectors of residues give a minor of size two equal to \(\omega-\bar\omega\ne0\) up to nonzero factors.
	Since the three holomorphic forms have zero residues and an invertible matrix of \(B\)-periods on the normalization, \(\det\Pi_c\) has a finite nonzero limit.
	Away from the nodes, there are disjoint embedded annuli about the five \(B\)-cycles, and the moduli of these annuli are bounded below in nearby fibers.
	By \eqref{eq:smooth-annulus} in Appendix~\ref{app:smooth-phase} and the Riemann bilinear relations, \(\mathbf c^*\Im(\Omega_C)\mathbf c\) is bounded below by a positive constant times \(\|\mathbf c\|^2\) for the \(B\)-periods \(\mathbf c\) of a differential, uniformly in the fiber.
	Hence the terms of the theta series are bounded by a summable Gaussian for every half-integral characteristic, and \(\mathcal R\) has a removable singularity.

	At a collision of two branch points with the same exponent \(m\in\{1,2\}\), let \(X_{\rm tail}\) and \(X_{\rm ell}\) be the covers of the rational tail and of \(E\) as in Section~\ref{sec:locus}. Since \(2m\) is prime to \(3\), the curves \(X_{\rm tail}\) and \(X_{\rm ell}\) meet at one separating node, which we call the attaching point.
	We choose \(s\) so that the two branch points have coordinates \(0\) and \(s^3\), and we set \(\xi=z/s^3\) on the tail.
	Since \(Y_C^3\) is \(s^{6m}\xi^m(\xi-1)^m\) times a unit and \(dz=s^3d\xi\), we have
	\[
		\ord_s(dz/Y_C)=3-2m,\qquad
		\ord_s(Q\,dz/Y_C^2)=\ord_s Q+3-4m,
	\]
	where \(\ord_s Q\) is \(0\) for \(m=1\) and \(6\) for \(m=2\) by the definition of \(Q\). Thus the two orders are \((1,-1)\) for \(m=1\) and \((-1,1)\) for \(m=2\).
	For the two forms in \(\boldsymbol\eta\) of order \(-1\) in \(s\), we take the numerators from a frame holomorphic in \(s^3\). The first numerator of this frame is nonzero at the collision, and the second vanishes there. We multiply by \(s\) the form with the nonzero numerator.
	On the tail, the vanishing numerator is \(O(s^3)\) at \(z=s^3\xi\), and the other form of order \(-1\) is \(O(s^2)\).
	At \(s=0\), the form multiplied by \(s\) restricts to a nonzero constant times \(d\xi/[\xi(\xi-1)]^{2/3}\) on \(X_{\rm tail}\) and to zero on \(X_{\rm ell}\). The restriction to \(X_{\rm tail}\) is holomorphic also at the attaching point.
	On \(X_{\rm ell}\), with a local parameter \(w\) at the attaching point satisfying \(z=w^3\), the forms \(dz/Y_C\) and \(Q\,dz/Y_C^2\) have orders \((0,-2)\) for \(m=1\) and \((-2,0)\) for \(m=2\) in \(w\), and the vanishing numerator supplies the factor \(w^3\).
	Hence the other four forms vanish on \(X_{\rm tail}\) and restrict to holomorphic differentials on \(X_{\rm ell}\). They form a basis of \(H^0(X_{\rm ell},\omega_{X_{\rm ell}})\), since the two forms of one character have linearly independent numerators and the other two forms have other characters.
	We represent symplectic bases of \(H_1(X_{\rm tail},\ZZ)\) and \(H_1(X_{\rm ell},\ZZ)\) by cycles that avoid the branch points and the attaching point. These bases give a symplectic basis of \(H_1(C_s,\ZZ)\) for the fiber \(C_s\) over \(s\ne0\) and a \(\sigma_*\)-equivariant identification \(H_1(C_s,\ZZ)\simeq H_1(X_{\rm tail},\ZZ)\oplus H_1(X_{\rm ell},\ZZ)\).
	On the arcs of these cycles, the cubes of \(s^{-2m}Y_C\) on the tail and of \(Y_C\) on \(E\) are holomorphic and nonzero in \(s\), including \(s=0\). Hence the \(A\)- and \(B\)-periods of the five forms are holomorphic in \(s\).
	At \(s=0\), the matrix of \(B\)-periods is block diagonal, with blocks that are invertible by the Riemann bilinear relations.
	Hence we have \(\ord_s\det\Pi_c=-1\). The matrix \(\Omega_C\) does not change under scaling of a form, and it extends holomorphically to \(s=0\) with value \(\diag(\Omega_{\rm tail},\Omega_{\rm ell})\), where \(\Omega_{\rm tail}\) and \(\Omega_{\rm ell}\) are the normalized period matrices of \(X_{\rm tail}\) and \(X_{\rm ell}\), respectively.
	Since \(\sigma^*\) fixes the theta characteristic \(\OO_C(T)\otimes f^*\OO_E([1/2]-[0])\), the restrictions of its quadratic form modulo two to \(H_1(X_{\rm tail},\FF_2)\) and \(H_1(X_{\rm ell},\FF_2)\) are \(\sigma_*\)-invariant. Let \(m_{\rm tail}\) and \(m_{\rm ell}\) be the characteristics of these restrictions.
	The theta characteristics of \(X_{\rm tail}\) form a torsor under \(X_{\rm tail}[2]\). On \(X_{\rm tail}[2]\), the endomorphism \(1-\omega\) is invertible, since \((1-\omega)(1-\bar\omega)=3\). Hence the trivial line bundle is the only invariant theta characteristic of \(X_{\rm tail}\), and it is odd.
	Thus \(\vartheta[m_*](0,\Omega_C(0))=\vartheta[m_{\rm tail}](0,\Omega_{\rm tail})\vartheta[m_{\rm ell}](0,\Omega_{\rm ell})=0\), and we obtain
	\[
		\vartheta[m_*](0,\Omega_C)=O(s),\qquad
		\ord_{s^3}\mathcal R\ge4 .
	\]

	\par\smallskip\noindent\textit{Dependence on \(u\), \(v\) and \(t\).}
	For \(\zeta\in\{u,v,t\}\), the shifts \(\zeta\mapsto\zeta+1\) and \(\zeta\mapsto\zeta+\tau_E\) do not change the cover.
	We identify the symplectic bases and theta characteristics by the isomorphism of the covers. Then \(\mathcal R\) changes only through \(\det\Pi_c\).
	The shifts by \(1\) change nothing, and Table~\ref{tab:quasi-periods} lists the multipliers under the shifts by \(\tau_E\), where \(\chi(\zeta)=\exp(-2\pi\sqrt{-1}(\tau_E+2\zeta))\).
	\begin{table}[htbp]
		\centering
		\caption{Multipliers under the shifts by \(\tau_E\).}\label{tab:quasi-periods}
		\begin{tabular}{lll}
			\hline
			Shift & Factor & Multiplier \\
			\hline
			\(u\mapsto u+\tau_E\) & \(Y_C^3\), \(Q\) & \(\chi(u)\), \(1\) \\
			 & \(\bigwedge_k\eta_k\), \(\mathcal R\) & \(\chi(u)^{-2}\), \(\chi(u)^8\) \\
			\(v\mapsto v+\tau_E\) & \(Y_C^3\), \(Q\) & \(\chi(v)^2\), \(\chi(v)\) \\
			 & \(\bigwedge_k\eta_k\), \(\mathcal R\) & \(\chi(v)^{-2}\), \(\chi(v)^8\) \\
			\(t\mapsto t+\tau_E\) & \(Y_C\), up to a cube root of unity & \(e^{-6\pi\sqrt{-1}\tau_E+4\pi\sqrt{-1}z-12\pi\sqrt{-1}t}\) \\
			 & diagonal entries for \(c=a,2a\) & \(e^{2\pi\sqrt{-1}\tau_E+4\pi\sqrt{-1}t}\), \(e^{-4\pi\sqrt{-1}\tau_E-8\pi\sqrt{-1}t}\) \\
			 & \(\vartheta_{11}(2t,\tau_E)\vartheta_{11}(4t,\tau_E)\) & \(e^{-20\pi\sqrt{-1}\tau_E-40\pi\sqrt{-1}t}\) \\
			 & \(\det\Pi_c\), \(\mathcal R\) & \(e^{16\pi\sqrt{-1}\tau_E+32\pi\sqrt{-1}t}\), \(e^{-64\pi\sqrt{-1}\tau_E-128\pi\sqrt{-1}t}\) \\
			\hline
		\end{tabular}
	\end{table}
	For the shifts of \(u\) and \(v\), the components of \(\boldsymbol\eta\) are taken in their given order. A cube root of the multiplier of \(Y_C^3\) enters \(\bigwedge_k\eta_k\) only through its sixth power, since the powers of \(Y_C\) in the denominators of \(\eta_1,\ldots,\eta_4\) have product \(Y_C^6\).
	For the shift of \(t\), the pairs \((P_c,J_c)\) transform triangularly, since \eqref{eq:smooth-quasiperiod} adds a multiple of \(P_c\) to \(J_c\) after multiplication by the same exponential as \(P_c\).
	The diagonal entries include \(Y_C^{-1}\) or \(QY_C^{-2}\) and are taken before division by \(\vartheta_{11}(c,\tau_E)\). Hence the multiplier of \(\det\Pi_c\) is the square of their product divided by the multiplier of \(\vartheta_{11}(2t,\tau_E)\vartheta_{11}(4t,\tau_E)\).
	For \(\zeta\in\{u,v\}\), the multipliers \(1\) and \(\chi(\zeta)^8\) of \(\mathcal R\) are those of \(\vartheta_{11}(2\zeta,\tau_E)^4\), a section of a line bundle of degree \(16\).
	For \(\zeta\in\{u,v\}\), each of the four points with \(2\zeta=0\) is a zero of order at least four.
	Thus \(\mathcal R\) has at least \(4\cdot4=16\) zeros at these points as a function of \(\zeta\), counted with multiplicity.
	For generic \(t\) and \(v\), as \(u\) varies on \(E\), at most one pair of branch points coincides at a time.
	The quotient of \(\mathcal R\) by \(\vartheta_{11}(2u,\tau_E)^4\) is a holomorphic elliptic function of \(u\), hence constant in \(u\).
	By applying the same argument with \(u\) and \(v\) interchanged, we obtain a function \(\psi\) of \(t\) such that
	\[
		\mathcal R(t,u,v)=\psi(t)\vartheta_{11}(2u,\tau_E)^4\vartheta_{11}(2v,\tau_E)^4 .
	\]
	Near any value of \(t\), we fix \(u'\) and \(v'\) so that, for every \(t\) in a neighborhood of this value, no two branch points collide and \(\vartheta_{11}(2u',\tau_E)\vartheta_{11}(2v',\tau_E)\ne0\).
	By evaluating the preceding equality at \((t,u',v')\), we see that \(\psi\) is holomorphic on this neighborhood.
	At the values of \(t\) where \(a\) or \(2a\) lies in \(\Lambda_E\), we use the column operations of Section~\ref{sec:smooth-elliptic}.
	The identity theorem gives the equality for every smooth configuration, and the right-hand side provides the local continuation of the left-hand side at simultaneous collisions.

	It remains to determine \(\psi(t)\).
	By Table~\ref{tab:quasi-periods}, the multiplier \(e^{-64\pi\sqrt{-1}\tau_E-128\pi\sqrt{-1}t}\) of \(\mathcal R\) under \(t\mapsto t+\tau_E\) is also that of \(\vartheta_{11}(1/2+2t,\tau_E)^{16}\).
	Both \(\mathcal R(t)\) and \(\vartheta_{11}(1/2+2t,\tau_E)^{16}\) are unchanged by \(t\mapsto t+1\).
	For every \(t\), we choose generic \(u\) and \(v\) to avoid collisions.
	Near each value of \(t\), we fix a point of \(E\) outside \([0]+[a]+[-a]\). The constant \(c_*\in\CC^*\) of Section~\ref{sec:smooth-a2} is the value of \(\sum_jX_js_j(0)/\phi_a\) at this point.
	Hence \(c_*\) is locally a unit in \(t\).
	As in the proof of Corollary~\ref{cor:theta-value-zero}, we have \(\vartheta[m_*](0,\Omega_C)=c_*\phi_a(1/2)\).
	Since \(\vartheta_{11}(1/2-2t,\tau_E)=\vartheta_{11}(1/2+2t,\tau_E)\), we obtain \(\mathcal R=c_*^8\vartheta_{11}(1/2,\tau_E)^8\vartheta_{11}(1/2+2t,\tau_E)^{16}/(\det\Pi_c)^4\).
	At the point \(1/2\) of \(E\), the two factors \(\vartheta_{11}(1/2+2t,\tau_E)\) and \(\vartheta_{11}(1/2-2t,\tau_E)\) of \(\phi_a(1/2)\) each vanish simply when \(2t\equiv1/2\) modulo \(\Lambda_E\).
	By using \((J_c-2\pi\sqrt{-1}mP_c)/\vartheta_{11}(c,\tau_E)\) as in Section~\ref{sec:smooth-elliptic}, we see that the determinant extends without zeros.
	The quotient of \(\mathcal R\) by \(\vartheta_{11}(1/2+2t,\tau_E)^{16}\) is therefore a holomorphic elliptic function of \(t\), and hence it is constant.
	It remains to determine its value at \(t=0\).

	\par\smallskip\noindent\textit{The hyperelliptic locus.}
	At \(t=0\), we have \(a=0\), and the branch points are symmetric under \(z\mapsto-z\).
	For \(\zeta\in\{u,v\}\), we set \(\Delta_\zeta(z)=\vartheta_{11}(z-\zeta,\tau_E)\vartheta_{11}(z+\zeta,\tau_E)\). We also set \(j_0=\Delta_u/\Delta_v\) and \(x=Y_C/\Delta_v\).
	Then we have \(x^3=j_0(z)\), and \(j_0\) is an even function of degree two.
	Let \(l_0,\ldots,l_3\) be the values of \(j_0\) at \(0\), \(1/2\), \(\tau_E/2\) and \((1+\tau_E)/2\), respectively.
	Since \(j_0\) is even of degree two, its fibers are the pairs \(\{z,-z\}\), and its ramification points are the four half-periods.
	Since the branch points \(u\), \(-u\), \(v\) and \(-v\) are distinct, we have \(2v\notin\Lambda_E\), and \(j_0\) has simple poles at \(\pm v\), which are not half-periods.
	Hence each \(j_0-l_k\) has a double zero at the corresponding half-period and simple poles at \(\pm v\), and \(j_0'\) has simple zeros at the four half-periods and double poles at \(\pm v\).
	Thus the zeros and poles of \(\prod_k(j_0-l_k)/(j_0')^2\) cancel, and this quotient is a nonzero constant.
	We choose a square root \(\kappa_{\rm hyp}\) of this constant.
	We set \(y=\kappa_{\rm hyp} j_0'\).
	From the definitions of \(y\) and \(\kappa_{\rm hyp}\), the evaluation of \(\prod_k(j_0-l_k)/(j_0')^2\) at \(z=u\), and the differentiation of \(x^3=j_0\), we have, respectively,
	\[
		y^2=\prod_{k=0}^3(x^3-l_k),\qquad
		\kappa_{\rm hyp}^2=\frac{\prod l_k\,\Delta_v(u)^2}{\vartheta_{11}'(0,\tau_E)^2\vartheta_{11}(2u,\tau_E)^2},
		\qquad \frac{dx}{y}=\frac{dz}{3\kappa_{\rm hyp} x^2}.
	\]
	Since the ramification divisor \(T\) consists of the two points over \(x=0\) and the two points over \(x=\infty\), we have \(T\sim2h_{\rm hyp}\) for the class \(h_{\rm hyp}\) of a fiber of \(x\).
	The class of \([1/2]-[0]\) on \(E\) is the class of \([1/2]+[0]\) minus the class of a fiber of \(j_0\colon E\to\PP^1\).
	The pullback by \(f\) of a fiber of \(j_0\) has class \(3h_{\rm hyp}\), since \(j_0\circ f\) is the cube of the hyperelliptic coordinate \(x\) on \(C\).
	Thus the theta characteristic \(\OO_C(T)\otimes f^*\OO_E([1/2]-[0])\) is the class of \(\sum_w[w]-h_{\rm hyp}\), where \(w\) runs over the six Weierstrass points over the cube roots of \(l_0\) and \(l_1\).
	Since \(u\), \(-u\), \(v\) and \(-v\) are distinct, the half-periods are neither zeros nor poles of \(j_0\). Hence the branch values \(l_k\) are finite and nonzero, and they are distinct, since \(j_0\) has degree two.
	Their cube roots give the twelve distinct roots of \(\prod_k(x^3-l_k)\), and \(C\) has genus five.

	\par\smallskip\noindent\textit{The hyperelliptic Thomae formula.}
	For a monic hyperelliptic equation \(y^2=\prod_{j=1}^{2g+2}(x-x_j)\) over \(\CC\), we assume that \(g\ge2\) and that the \(x_j\) are distinct.
	Let \(B_{\rm hyp}\) be the matrix of periods of \(x^k dx/y\) for \(0\le k<g\) over the ordered \(B\)-cycles of a symplectic basis, and let \(\Omega\) be the normalized period matrix in this basis.
	Let \(w_j\) be the point over \(x_j\), and let \(h_{\rm hyp}\) be the class of a fiber of \(x\).
	For a partition of the indices into sets \(\mathcal S_1\) and \(\mathcal S_2\) of size \(g+1\), the even characteristic \(m_S\) of \(\OO(\sum_{j\in \mathcal S_1}[w_j]-h_{\rm hyp})\) satisfies
	\[
		\vartheta[m_S](0,\Omega)^8
		=\frac{(\det B_{\rm hyp})^4}{(2\pi)^{4g}}
		\prod_{\nu=1}^2\ \prod_{\substack{j<k\\ j,k\in \mathcal S_\nu}}(x_j-x_k)^2 .
	\]
	We obtain this formula from \cite[Thm.~3.2.3, p.~43]{deJong}, where one branch point is at infinity and the differentials are \(x^kdx/(2y)\).
	We choose a root \(l\) indexed by \(\mathcal S_2\), and we set
	\[
		s=\frac1{x-l},\qquad c=\prod_{l'\ne l}(l-l'),\qquad y_{\rm new}=\frac{s^{g+1}y}{\sqrt c},\qquad
		\frac{x^k\,dx}{y}=-c^{-1/2}(1+ls)^ks^{g-1-k}\,\frac{ds}{y_{\rm new}}.
	\]
	The equation for \((s,y_{\rm new})\) is monic, and the Weierstrass point over \(l\) has the last index in de Jong's ordering.
	For \(k\in\mathcal S_1\), the relation \(2[w_k]\sim h_{\rm hyp}\) gives \(\sum_{j\in\mathcal S_1}[w_j]-h_{\rm hyp}\sim\sum_{j\in\mathcal S_1-\{k\}}[w_j]-[w_k]\).
	With \(\mathcal S_{\rm odd}=\{1,3,\ldots,2g+1\}\), this class has characteristic \(\eta_{\mathcal S_1\mathbin{\triangle}\mathcal S_{\rm odd}}\) in the notation of \cite[Lem.~4.5.4(ii), p.~63]{deJong}. Hence the set \(S\mathbin{\triangle}\mathcal S_{\rm odd}\) of \cite[Thm.~3.2.3, p.~43]{deJong} is \(\mathcal S_1\).
	Let \(\mathcal D_x\) be the product of the squared differences in the formula, and let \(\mathcal D_s\) be the analogous product for the roots in \(s\), without the pairs containing infinity.
	The factor \(x_j-l\) occurs in the denominator of \(\mathcal D_s\) to the power \(2g\) for \(j\in\mathcal S_1\) and to the power \(2(g-1)\) for the other \(j\) with \(x_j\ne l\). For \(j\in\mathcal S_2\), the omitted pair \(\{x_j,l\}\) supplies two more powers.
	This count and the determinant \(\pm c^{-g/2}\) of the substitution of differentials give
	\[
		\mathcal D_s=c^{-2g}\mathcal D_x,\qquad
		(\det B_{\rm new})^4=c^{2g}(\det B_{\rm hyp})^4 ,
	\]
	where \(B_{\rm new}\) is the matrix of periods of \(s^kds/y_{\rm new}\) for \(0\le k<g\).
	De Jong's period matrix is \(\Transpose{B_{\rm new}}/2\), and his factor \(\pi^{-4g}\) times the fourth power of its determinant is \((2\pi)^{-4g}(\det B_{\rm new})^4\).
	We pass from the basis attached to de Jong's ordering to our basis. Under this change, the theta transformation law above multiplies the eighth power of the theta constant and the fourth power of the determinant of periods by the same factor. Hence the formula holds in our basis.

	\par\smallskip\noindent\textit{Evaluation at \(t=0\).}
	In the partition into the six cube roots of \(l_0\) and \(l_1\) and the six cube roots of \(l_2\) and \(l_3\), each \(x^3-l_k\) contributes its discriminant \(-27l_k^2\) and each pair of cubics in one part contributes its squared resultant.
	Thus
	\[
		\vartheta[m_*](0,\Omega_C)^8=(2\pi)^{-20}(\det B_{\rm hyp})^4\,3^{12}
		(\textstyle\prod l_k)^2 ((l_0-l_1)(l_2-l_3))^6.
	\]
	At \(t=0\), the numerators of \(\boldsymbol\eta\) are \(P_0=\vartheta_{11}(z,\tau_E)^2\) and the limit of \(J_c/\vartheta_{11}(c,\tau_E)\) in Section~\ref{sec:smooth-elliptic}, and we have \(Q=\Delta_v\).
	After division by \(\Delta_v\), they give
	\[
		f_1=\frac{\vartheta_{11}(z,\tau_E)^2}{\Delta_v},\qquad
		f_2=\frac{\vartheta_{11}'(z,\tau_E)^2-\vartheta_{11}(z,\tau_E)\vartheta_{11}''(z,\tau_E)}{\vartheta_{11}'(0,\tau_E)\Delta_v},
	\]
	which are even, have poles bounded by \([v]+[-v]\), and are therefore linear combinations of \(1\) and \(j_0\).
	Let \(d_*\) be the determinant of the matrix of their coefficients with respect to \(1\) and \(j_0\).
	Since \(j_0(u)=0\), \(j_0(0)=\vartheta_{11}(u,\tau_E)^2/\vartheta_{11}(v,\tau_E)^2\ne0\) and \(f_1(0)=0\), evaluation at \(u\) and \(0\) gives
	\[
		d_*=f_1(u)\,\frac{f_2(0)}{j_0(0)}
		=\frac{\vartheta_{11}(u,\tau_E)^2}{\Delta_v(u)}\cdot\Bigl(-\frac{\vartheta_{11}'(0,\tau_E)}{\vartheta_{11}(u,\tau_E)^2}\Bigr)
		=-\frac{\vartheta_{11}'(0,\tau_E)}{\Delta_v(u)} .
	\]
	Relative to \(dz\), the ordered basis \((f^*dz/3,\boldsymbol\eta)\) is represented by \(1/3,f_1/x,f_2/x,f_1/x^2,f_2/x^2\), and \(x^kdx/y\) by \(x^{k-2}/(3\kappa_{\rm hyp})\) for \(0\le k<5\).
	In the basis \(x^{-2},\ldots,x^2\) of monomials, these two families have determinants \(\pm d_*^2/3\) and \((3\kappa_{\rm hyp})^{-5}\), respectively. Hence
	\[
		(\det B_{\rm hyp}/\det\Pi_c)^4=3^{-16}\kappa_{\rm hyp}^{-20}d_*^{-8},
	\]
	and both sides are unchanged if we replace \(\kappa_{\rm hyp}\) by \(-\kappa_{\rm hyp}\).
	Let \(\wp\) be the Weierstrass \(\wp\)-function of the lattice \(\Lambda_E\). We set \(U_{\wp}=\wp(u)\) and \(V_{\wp}=\wp(v)\).
	By writing the Weierstrass sigma function of \(\Lambda_E\) in terms of the odd Jacobi theta function in the addition formula \cite[(23.10.3), (23.6.9)]{DLMFwp}, we have
	\[
		j_0(z)=(\vartheta_{11}(u,\tau_E)/\vartheta_{11}(v,\tau_E))^2(\wp(z)-U_{\wp})/(\wp(z)-V_{\wp}).
	\]
	By using \(\wp'(z)^2=4\prod_{j=1}^3(\wp(z)-\wp(\epsilon_j))\) for the three nonzero half-periods \(\epsilon_j\) and by differentiating the addition formula \cite[(23.10.3)]{DLMFwp} in one variable at the diagonal, we obtain
	\[
		\wp'(z)=-\vartheta_{11}'(0,\tau_E)^3\vartheta_{11}(2z,\tau_E)/\vartheta_{11}(z,\tau_E)^4.
	\]
	By evaluation at the four half-periods, we have
	\[
		\prod l_k=\vartheta_{11}(2u,\tau_E)^2/\vartheta_{11}(2v,\tau_E)^2,\qquad
		((l_0-l_1)(l_2-l_3))^2=
		\left(\frac{4\Delta_v(u)^2\pi^2\vartheta_{10}(0,\tau_E)^4}
			{\vartheta_{11}'(0,\tau_E)^2\vartheta_{11}(2v,\tau_E)^2}\right)^2,
	\]
	where \(\wp((1+\tau_E)/2)-\wp(\tau_E/2)=\pi^2\vartheta_{10}(0,\tau_E)^4\) by \cite[(23.6.3)--(23.6.4), \(2\omega_1=1\)]{DLMFwp}.
	We substitute these two values together with \(\kappa_{\rm hyp}^2\) and \(d_*\) into the hyperelliptic Thomae formula and into \((\det B_{\rm hyp}/\det\Pi_c)^4\).
	Then the factors \(\Delta_v(u)\) and \(\vartheta_{11}'(0,\tau_E)\) cancel, the numerical coefficient is \(3^{12-16}4^6\pi^{12}/(2\pi)^{20}=1/[3^4(2\pi)^8]\), and a direct computation gives
	\[
		\mathcal R|_{t=0}=
		\vartheta_{11}(2u,\tau_E)^4\vartheta_{11}(2v,\tau_E)^4\vartheta_{10}(0,\tau_E)^{24}/[3^4(2\pi)^8].
	\]
	Since \(\mathcal R/\vartheta_{11}(1/2+2t,\tau_E)^{16}\) does not depend on \(t\), we have
	\[
		\mathcal R(t)=\mathcal R(0)\vartheta_{11}(1/2+2t,\tau_E)^{16}/\vartheta_{11}(1/2,\tau_E)^{16}.
	\]
	By using \(\vartheta_{11}(1/2,\tau_E)^{16}=\vartheta_{10}(0,\tau_E)^{16}\) and \(\vartheta_{11}(1/2-a,\tau_E)=\vartheta_{11}(1/2+a,\tau_E)\), we obtain \eqref{eq:smooth-absolute}.
\end{proof}

\section{The Sign in the Formula for the Square}\label{app:smooth-phase}
In this appendix, we determine the sign in Theorem~\ref{th:period-formula} by showing that the fourth root of unity \(\kappa_{\rm sm}\) of \eqref{eq:smooth-eighth} equals \(-1\).
\begin{proof}[Completion of the proof of Theorem~\ref{th:period-formula-body}]
	By using a new basis of cycles, we compute the limit of \(\kappa_{\rm sm}\) along a path with \(\tau_E\to\sqrt{-1}\infty\). By \eqref{eq:smooth-period-block}, we have
	\[
		\mathbf a_1=(1+r)e_1+re_2,\qquad \mathbf a_2=e_3/\delta.
	\]
	By substituting \(e_1=c_1-c_2\) and \(e_2=c_1+rc_2\) of Section~\ref{sec:marking} into \(\mathbf a_1\) and into \(\mathbf F_1=v=e_1+e_2\) of Section~\ref{sec:five}, we have
	\[
		\mathbf a_1=\delta c_1+2r^2c_2,\qquad \mathbf F_1=2c_1-\delta r^2c_2.
	\]
	We replace \((\mathbf a_1,\mathbf F_1)\) by \((r^2c_2,c_1)\) and retain \((\mathbf a_2,\mathbf F_2)\). In the new basis, the ordered \(B\)-cycles and \(A\)-cycles are
	\[
		B:\ (r^2c_2,\mathbf a_2,c_2,r\mathbf a_2),\qquad A:\ (rc_1,r\mathbf F_2,-c_1,-\mathbf F_2).
	\]
	Let \(P_{B,\mathrm v}\) and \(P_{A,\mathrm v}\) be the matrices of periods of \(\boldsymbol\eta\) over these ordered \(B\)-cycles and \(A\)-cycles, respectively. We set \(\tau_{\mathrm v}=P_{A,\mathrm v}P_{B,\mathrm v}^{-1}\). On the cycles with indices one and three, with the \(A\)-cycles first, the matrix that takes the column of the new cycles to the column of the old cycles is
	\[
		\begin{pmatrix}2I&K_{+}\\ K_{-}&2I\end{pmatrix},\quad
		K_{-}=\begin{pmatrix}2&-1\\-1&2\end{pmatrix},\quad
		K_{+}=\begin{pmatrix}2&1\\1&2\end{pmatrix},\qquad K_{-}K_{+}=3I .
	\]
	Here \(I=\diag(1,1)\), the rows follow from \(\delta c_1=2rc_1-(-c_1)\) and the expression for \(\mathbf F_1\), and the cycles with indices two and four are fixed. Since \(K_{-}\) and \(K_{+}\) are symmetric and \(4I-K_{-}K_{+}=I\), both bases have the intersection matrix \(\mathcal J_{I_4}\).

	\par\smallskip\noindent\textit{The constant in the transformation formula.}
	Let \(\tau'\) be the submatrix of \(\tau_{\mathrm v}\) formed by the rows and columns with indices one and three. Then we have
	\[
		\frac{\det P_{B,0}}{\det P_{B,\mathrm v}}=\det(K_{-}\tau'+2I).
	\]
	Since the diagonals of \(2K_{-}\) and \(2K_{+}\) are even, the transformation fixes the zero characteristic. By the transformation formula of theta constants \cite[Ch.~V, \S1, Thm.~2, Cor., p.~176]{Igusa}, the squared theta constant transforms by this determinant times a constant that depends only on the transformation. To evaluate this constant, we replace \(\tau_{\mathrm v}\) by the point of \(\mathfrak S_4\) whose block on the indices one and three is \(\tau'=(-2+\sqrt{-1}\tilde y)K_{-}^{-1}\) with \(\tilde y>0\). Its block on the indices two and four is \(\diag(\sqrt{-1},\sqrt{-1})\), and its other entries are zero. The block \(\tau'\) of size two transforms to \(\tau''\), and we have
	\[
		\tau''=(2+\sqrt{-1}/\tilde y)K_{-}^{-1},\qquad \det(K_{-}\tau'+2I)=-\tilde y^2.
	\]
	As \(\tilde y\to\infty\),
	\[
		\vartheta[0](0,\tau')\to1,\qquad
		\frac{\vartheta[0](0,\tau'')}{\tilde y}\to
		\frac{\sqrt{\det K_{-}}}{9}\sum_{n\in(\ZZ/3)^2}\omega^{2(n_1-n_2)^2}
		=\frac{1+2\omega^2}{\sqrt3}=-\sqrt{-1} .
	\]
	In the preceding display, we use \(e^{2\pi\sqrt{-1}\Transpose nK_{-}^{-1}n}=\omega^{2(n_1-n_2)^2}\). On each residue class of \(n\) modulo \(3\), the terms of \(\vartheta[0](0,\tau'')\) have a common phase, and the sum of their absolute values divided by \(\tilde y\) is a Riemann sum and tends to
	\[
		\frac19\int_{\mathbb R^2}e^{-\pi\Transpose xK_{-}^{-1}x}\,dx.
	\]
	Thus the squared theta constant transforms with the constant \((-\sqrt{-1})^2/(-1)=1\). By the proof of Lemma~\ref{lem:rows}, the theta constant with zero characteristic in the basis for \(P_{B,0}\) is \(\Theta_0(W)\). With the constant \(1\) and the formula for \(\det P_{B,0}/\det P_{B,\mathrm v}\), the transformation law gives
	\[
		\frac{\Theta_0(W)^2}{\det P_{B,0}}
		=\frac{\vartheta[0](0,\tau_{\mathrm v})^2}{\det P_{B,\mathrm v}}.
	\]
	Hence \(\kappa_{\rm sm}\) is the quotient of \(3(2\pi)^2\vartheta[0](0,\tau_{\mathrm v})^2\) by the denominator of \eqref{eq:smooth-eighth} with \(\det P_{B,\mathrm v}\) in place of \(\det P_{B,0}\). It remains to find the limits of \(\vartheta[0](0,\tau_{\mathrm v})^2\) and of this denominator.

	\par\smallskip\noindent\textit{A simultaneous limit of the periods.}
	In the coordinates on \(\CC\) before the translation by \(-(q_1+q_2)/2\) in Section~\ref{sec:smooth-elliptic}, we take the path
	\[
		\tau_E=\sqrt{-1}y,\qquad (p_1,q_1,p_2,q_2)=(1/8,1/2,1/2+1/y,7/8),\qquad y\to+\infty .
	\]
	The path starts at the base point of Section~\ref{sec:smooth-elliptic}, where \(y=64\). For \(y\ge64\), we have \(1/8<1/2<1/2+1/y<7/8\), and the four points are distinct modulo \(\Lambda_E\). We transport the marking along this path. In the translated coordinates, \(2a=-1/2+2/(3y)\) is real and not an integer. Hence we have \(\vartheta_{11}(2a,\tau_E)\ne0\).
	By Section~\ref{sec:marking}, we have \(e_3=(r-r^2)\gamma^{\rm hor}_0\), where \(\gamma^{\rm hor}_0\) is the lift of the horizontal loop to sheet \(0\). Thus \(\mathbf a_2\) is the projection of \(\gamma^{\rm hor}_0\) to \((1-e_{\rm inv})H_1(C,\mathbb Q)=H_1(P,\mathbb Q)\). Over the horizontal cylinder \(\{z:1<\Im z<y-1\}/\ZZ\), where \(\ZZ\) acts by integer translations, the three lifts of the oriented circle \(x\mapsto x+\sqrt{-1}y/2\), \(x\in\mathbb R/\ZZ\), have the projections \(\mathbf a_2\), \(r\mathbf a_2\) and \(r^2\mathbf a_2\). The annulus \(2/y<|z-q_1|<1/16\) also lifts to three annuli. The inverse image of its inner disk retracts onto the three lifts of \([q_1,p_2]\), whose differences generate \(\ZZ r^2c_2+\ZZ c_2\). This inverse image has three boundary circles, since the monodromy around the disk is trivial, and genus zero by the Riemann--Hurwitz formula, since the disk contains two totally ramified branch points. Hence the classes of these circles generate \(\ZZ r^2c_2+\ZZ c_2\). For a linear combination \(\eta'\) of \(\eta_1,\ldots,\eta_4\), let \(\mathbf c\) be the column of its periods over the new \(B\)-cycles \(r^2c_2,\mathbf a_2,c_2,r\mathbf a_2\). The periods of \(\eta'\) around the six annuli determine \(\mathbf c\) by the preceding relations in homology. For an annulus with coordinate \(w=x+\sqrt{-1}t\), \(x\bmod1,\ 0<t<m\), let \(F\) be the function with \(\eta'=F(w)\,dw\). For the class \(c\) of the circle \(x\mapsto x+\sqrt{-1}t\), oriented by increasing \(x\), the Cauchy--Schwarz inequality gives
	\begin{equation}\label{eq:smooth-annulus}
	\begin{aligned}
		m\left|\int_c\eta'\right|^2
		&=\int_0^m\left|\int_0^1 F(x+\sqrt{-1}t)\,dx\right|^2dt\\
		&\le\int_0^m\int_0^1 |F(x+\sqrt{-1}t)|^2\,dx\,dt
		=\frac{\sqrt{-1}}2\int_{\rm annulus}\eta'\wedge\bar\eta' .
	\end{aligned}
	\end{equation}
	The six annuli are disjoint. By cutting \(C\) along a symplectic basis and applying Stokes' theorem, we have
	\[
		\int_C\eta'\wedge\bar\eta'=\sum_j\left(
		\int_{B_j}\eta'\,\overline{\int_{A_j}\eta'}
		-\int_{A_j}\eta'\,\overline{\int_{B_j}\eta'}\right).
	\]
	The right-hand side is invariant under rational symplectic changes of the basis. The pullback of \(\eta'\) along \(f^*\colon E\to\Jac(C)\) is zero. The columns of periods of \(\eta'\) over the new \(B\)-cycles and \(A\)-cycles are \(\mathbf c\) and \(\tau_{\mathrm v}\mathbf c\), respectively. Hence we have
	\[
		\mathbf c^*(\Im\tau_{\mathrm v})\mathbf c
		=\frac{\sqrt{-1}}2\int_C\eta'\wedge\bar\eta'.
	\]
	The right-hand side is bounded below by a positive constant multiple of \(\min\{y-2,(2\pi)^{-1}\log(y/32)\}\|\mathbf c\|^2\). The least eigenvalue \(\lambda_{\min}(\Im\tau_{\mathrm v})\) therefore tends to infinity. In \(\vartheta[0](0,\tau_{\mathrm v})\), the sum of the absolute values of the terms with nonzero summation index tends to zero.

	It remains to compute the limit of the denominator. We set \(\lambda_y=e^{-\pi y/4}\), \(s_p=\sin\pi(q_1-p_1)>0\) and \(s_q=\sin\pi(q_2-q_1)>0\). By Euler's beta integral and the reflection formula \cite[(5.12.1), (5.5.3)]{DLMFgamma}, the beta function \(\mathrm B\) and the gamma function satisfy \(\mathrm B(1/3,2/3)=\varGamma(1/3)\varGamma(2/3)=\pi/\sin(\pi/3)=2\pi/\sqrt3\).
	By translating the points as in Section~\ref{sec:smooth-elliptic}, we have \(a\to-1/4\). To obtain a finite nonzero limit of the determinant, we multiply columns two and four of \(P_{B,\mathrm v}\) by \(\lambda_y\). On bounded real intervals, the defining theta series gives the following expansions, and the first expansion remains valid with an error \(O(\lambda_y^9)\) after differentiation:
	\[
		\vartheta_{11}(z,\tau_E)=-2\lambda_y\sin\pi z+O(\lambda_y^9),\qquad
		\lambda_y J_c(z)/\vartheta_{11}(c,\tau_E)=-2\pi\lambda_y^2(1+o(1)),\quad c=a,2a .
	\]
	Since \(|\sin(n x)|\le n|\sin x|\) for positive integers \(n\), the error term in the first expansion is bounded by a constant multiple of \(\lambda_y^9|\sin\pi z|\) for real \(z\). On \(\tilde I_2\), we have \(Y_C^3<0\) and \(Q<0\). We first take \(Y_C\) to be the real cube root of \(Y_C^3\) on \(\tilde I_2\). By the substitution \(z=q_1+t/y\), we obtain the following limits of the integrals over \(\tilde I_2\) for columns two and four:
	\[
		u_{\rm I}=\int_0^1\frac{t^{-2/3}(1-t)^{-1/3}}{2s_p^{1/3}s_q^{2/3}}\,dt,\qquad
		u_{\rm II}=\int_0^1\frac{t^{-1/3}(1-t)^{-2/3}}{2s_p^{2/3}s_q^{1/3}}\,dt .
	\]
	After the substitution, each of the two integrands divided by the corresponding integrand of \(u_{\rm I}\) or \(u_{\rm II}\) tends uniformly to one. This follows from the uniform estimate \(\vartheta_{11}(x,\tau_E)/(-2\lambda_y\sin\pi x)=1+O(\lambda_y^8)\), where the quotient is extended to the zeros of \(\sin\pi x\) by continuity. The change of variable \(dz=dt/y\) cancels the factor \(y\) from \(\vartheta_{11}(z-q_1,\tau_E)\) and \(\vartheta_{11}(z-p_2,\tau_E)\). For columns one and three, the absolute values of the integrands are bounded by constant multiples of the integrands of \(u_{\rm I}\) and \(u_{\rm II}\), respectively. If we replace \(Y_C\) on \(\tilde I_2\) by \(\omega^nY_C\), then columns one and two are multiplied by \(\xi_{\rm cut}=\omega^{-n}\), and columns three and four by \(\xi_{\rm cut}^2\).

	Along a representative of \(\gamma^{\rm hor}_0\) on the line \(\Im z=y/4\), the leading Fourier terms give
	\[
		\begin{aligned}
			\vartheta_{11}(z,\tau_E)&=-\sqrt{-1}\lambda_y e^{-\pi\sqrt{-1}z}(1+O(e^{-\pi y/2})),\\
			\vartheta_{11}'(z,\tau_E)/\vartheta_{11}(z,\tau_E)&=-\pi\sqrt{-1}+O(e^{-\pi y/2})
		\end{aligned}
	\]
	uniformly in \(\Re z\) on bounded subsets of \(\mathbb R\). Up to the choice of sheet, the leading term of \(Y_C\) is
	\[
		(-\sqrt{-1}\lambda_y)^2e^{-2\pi\sqrt{-1}z+\pi\sqrt{-1}a}.
	\]
	With this term, the sums \(q_1+q_2=0\) and \(p_1+p_2=3a\) give the limit \((\xi_{\rm hor},0,\xi_{\rm hor}^2,0)\) for the four integrals along \(\gamma^{\rm hor}_0\) after columns two and four are multiplied by \(\lambda_y\), where \(\xi_{\rm hor}^3=1\). The two logarithmic derivatives in \(J_c/P_c\) have the same leading term \(-\pi\sqrt{-1}\), which cancels in their difference. Since \(\mathbf a_2=(1-e_{\rm inv})\gamma^{\rm hor}_0\) and each \(\eta_k\) lies in the \(\omega\)- or \(\bar\omega\)-eigenspace of \(\sigma^*\), we have \(\int_{\mathbf a_2}\eta_k=\int_{\gamma^{\rm hor}_0}\eta_k\). On \(r^2c_2=r^2(1-r)\tilde I_2\), the two pairs of columns acquire the additional factors \(k_1=\omega^2(1-\omega)\) and \(\bar k_1\), respectively.

	We denote the top two rows of the rescaled matrix by \((U_*,V_*)\), where \(U_*\) and \(V_*\) are matrices of size two. As in the remark after \eqref{eq:smooth-period-block}, its bottom two rows are \((\omega U_*,\bar\omega V_*)\), and the row operation in that remark gives
	\[
		\lambda_y^2\det P_{B,\mathrm v}=(\bar\omega-\omega)^2\det U_*\det V_*
		\longrightarrow -3|k_1|^2u_{\rm I}u_{\rm II}=-\frac{9\mathrm B(1/3,2/3)^2}{4s_ps_q}.
	\]
	Since the \((2,2)\)-entries of \(U_*\) and \(V_*\) tend to zero, their bounded \((1,1)\)-entries do not affect the limits of \(\det U_*\) and \(\det V_*\). The two minus signs in \(\det U_*\) and \(\det V_*\) cancel, and the choices of cube roots contribute \(\xi_{\rm cut}^3\xi_{\rm hor}^3=1\).
	We also have
	\[
		\lambda_y^{-2}\vartheta_{11}(p_1-p_2,\tau_E)\vartheta_{11}(q_1-q_2,\tau_E)\to4s_ps_q.
	\]
	Since \(a\) is real along this path, each term of \(\vartheta_{A_2}(a\mathbf d,\sqrt{-1}y)\) with \(\nu\ne0\) has absolute value \(e^{-\pi y(\nu,\nu)}\). Since the terms are bounded by a summable Gaussian for \(y\ge1\), the series tends to its constant term \(1\). With \(\det P_{B,\mathrm v}\) in place of \(\det P_{B,0}\), the denominator in \eqref{eq:smooth-eighth} divided by \(3(2\pi)^2\) therefore has the limit
	\[
		\lim_{y\to+\infty}
		\frac{\det P_{B,\mathrm v}\,\vartheta_{11}(p_1-p_2,\tau_E)\,
			\vartheta_{11}(q_1-q_2,\tau_E)\,\vartheta_{A_2}(a\mathbf d,\sqrt{-1}y)^2}{3(2\pi)^2}
		=-\frac{9\mathrm B(1/3,2/3)^2}{3(2\pi)^2}=-1.
	\]
	Since \(\vartheta[0](0,\tau_{\mathrm v})^2\to1\), we have
	\[
		\kappa_{\rm sm}\to1/(-1)=-1.
	\]
	Since \(\kappa_{\rm sm}\in\{1,-1,\sqrt{-1},-\sqrt{-1}\}\), the function \(\kappa_{\rm sm}\) equals \(-1\) for large \(y\), which is the value used in Section~\ref{sec:smooth-periods} to obtain \eqref{eq:smooth-square}.
\end{proof}

\section*{Funding}
The author was supported by JST SPRING, Grant Number JPMJSP2119.

\end{document}